\documentclass[12pt]{amsart}
\usepackage[utf8]{inputenc}
\usepackage{tikz}
\usetikzlibrary{arrows.meta}
\usetikzlibrary{calc}
\usepackage{graphicx}
\usepackage{float}
\usepackage[T1]{fontenc}
\usepackage{lmodern}
\usepackage{amsmath,amssymb,amsthm,mathtools}
\usepackage[a4paper,margin=27mm]{geometry}
\usepackage{microtype}
\usepackage{enumitem}
\usepackage[colorlinks=true,linkcolor=blue,citecolor=blue,urlcolor=blue]{hyperref}
\usepackage{tikz-cd}
\usepackage{booktabs,tabularx}
\hypersetup{pdftitle={Projectively induced Kahler--Einstein metrics on compact threefolds}}
\numberwithin{equation}{section}
\newtheorem{theorem}{Theorem}[section]
\newtheorem{proposition}[theorem]{Proposition}
\newtheorem{lemma}[theorem]{Lemma}
\newtheorem{corollary}[theorem]{Corollary}
\theoremstyle{definition}

\newtheorem{remark}[theorem]{Remark}
\newtheorem{example}[theorem]{Example}
\newcommand{\R}{\mathbb R}
\newcommand{\Q}{\mathbb Q}
\newcommand{\C}{\mathbb C}
\newcommand{\ii}{\sqrt{-1}}
\DeclareMathOperator{\Sing}{Sing}
\DeclareMathOperator{\ord}{ord}
\DeclareMathOperator{\Ric}{Ric}
\allowdisplaybreaks[1]
\newcommand{\PP}{\mathbb P}
\newcommand{\OO}{\mathcal O}
\newcommand{\FS}{\mathrm{FS}}
\newcommand{\Id}{\mathrm{Id}}
\DeclareMathOperator{\wt}{wt}
\DeclareMathOperator{\Span}{span}
\DeclareMathOperator{\Hess}{Hess}
\DeclareMathOperator{\codim}{codim}
\DeclareMathOperator{\adj}{adj}
\DeclareMathOperator{\rank}{rank}
\newcommand{\pub}[1]{\href{https://doi.org/#1}{\textsc{doi}:\nolinkurl{#1}}}

\title[Projectively induced K\"ahler--Einstein threefolds]{Projectively induced K\"ahler--Einstein metrics\\ on compact threefolds}
\author{Ching-Hsien Lee}
\address{Department of Mathematics, Rutgers University, Piscataway, NJ 08854, U.S.A.}
\email{cl1539@math.rutgers.edu}
\date{}

\begin{document}

\begin{abstract}
Let $(X,g)$ be a compact connected K\"ahler--Einstein manifold of complex dimension $n \geq 1$ admitting a holomorphic isometric immersion into a finite-dimensional complex projective space. We prove that $(X,g)$ is homogeneous when $n = 3$. In arbitrary dimension $n$, let $R$ denote the anticanonical section on $X \times \overline X$ determined by $g$. For any choice of local coordinates on $X$ and $\overline X$ and any positive rational weights, the weighted order of vanishing of $R$ is at most the sum of the weights. Moreover, the metric is homogeneous if and only if the pairs $(p,q)$ at which equality holds for some choice of coordinates and weights project onto a Zariski dense subset of $\overline X$, a criterion that depends only on the $(n(n-1)+1)$-jets of $R$ for $n \geq 3$ and the $(n(n+1)-1)$-jets for $n \leq 2$.
\end{abstract}

\maketitle
\markboth{Projectively induced K\"ahler--Einstein threefolds}{Projectively induced K\"ahler--Einstein threefolds}

\section{Introduction}\label{intro}

A K\"ahler metric $g$ on a connected complex manifold $X$ is \emph{projectively induced} if there is a holomorphic immersion $\iota \colon X \to \PP^N$, with $N < \infty$, such that
\[
    g = \iota^* g_{\FS},
\]
where $g_{\FS}$ is the Fubini--Study metric. We fix the normalization of its K\"ahler form $\omega_{\FS}$ by requiring
\[
    \iota^*\omega_{\FS} = \ii\partial\bar\partial\log\|\mathbf{s}\|^2
\]
for every local holomorphic lift $\mathbf{s}$ of $\iota$. The manifold $(X,g)$ is \emph{homogeneous} if its holomorphic isometry group acts transitively on $X$.

Takeuchi \cite{Tak} classified all homogeneous K\"ahler submanifolds of complex projective space. Di Scala and Sombra \cite[Conjecture~1.1]{DS} state the conjecture that every compact projectively induced K\"ahler--Einstein manifold is homogeneous. Loi and Zedda \cite[Ch.~4]{LZ18} discuss the analogous conjecture for complete manifolds. In the complete case, the assumption $N < \infty$ is essential since there exist complete nonhomogeneous K\"ahler--Einstein manifolds admitting a K\"ahler immersion into $\PP^\infty$ \cite{HWZ,LZ11}. Our main result settles the compact case of the conjecture in dimension three.

\begin{theorem}\label{main}
Every compact connected projectively induced K\"ahler--Einstein threefold is homogeneous.
\end{theorem}

\subsection{Weighted orders of vanishing}

Let $(X,g)$ be a compact connected projectively induced K\"ahler--Einstein manifold of dimension $n \geq 1$. We write $\bar p \in \overline X$ and $\bar q \in X$ for the points corresponding to $p \in X$ and $q \in \overline X$. By Lemma~\ref{lem:kernel}, polarizing $(\det(g_{i\bar j}))^{-1}$ gives a holomorphic section $R$ of $(-K_X)\boxtimes(-K_{\overline X})$ on $X \times \overline X$. Here, $\boxtimes$ denotes the external tensor product. Denote by $\OO^\times$ the sheaf of nowhere vanishing holomorphic functions. With respect to local frames of $-K_X$ and $-K_{\overline X}$, let $f(x,q)$ be the representative of $R$ near $(p,q)$. The matrix $M = (\partial_{x_i}\partial_{q_j}\log f)_{1 \leq i,j \leq n}$ satisfies the polarized Einstein equation
\begin{equation}\label{eq:basic}
    f\det M = U \in \OO_{X \times \overline X,(p,q)}^\times.
\end{equation}
Choose local coordinates $\mathbf{z}$ on $X$ centered at $p$ and $\mathbf{u}$ on $\overline X$ centered at $q$. For positive rational weights $a = (a_1,\ldots,a_n)$ and $b = (b_1,\ldots,b_n)$, define
\[
    \wt_{a,b} f = \min\{a \cdot I + b \cdot J \mid [\mathbf{z}^I \mathbf{u}^J]f \neq 0\},
\]
where $[\mathbf{z}^I \mathbf{u}^J]f$ denotes the coefficient of $\mathbf{z}^I \mathbf{u}^J$ in the Taylor expansion of $f$ at $(p,q)$. Multiplication by a holomorphic unit preserves the weighted order, so $\wt_{a,b} f$ is independent of the choice of local frames. The proof of Theorem~\ref{main} rests on the following characterization of homogeneity in arbitrary dimension.

\begin{theorem}\label{rigid}
For every $(p,q) \in X \times \overline X$, every choice of local coordinates at $p$ and $q$, and all positive rational weights $a,b$, one has
\begin{equation}\label{eq:wt}
    \wt_{a,b} f \leq \sum_{i = 1}^n a_i + \sum_{i = 1}^n b_i.
\end{equation}
Let $\mathcal E \subset \overline X$ consist of points $q$ for which one can choose $p \in X$, local coordinates at $p$ and $q$, and positive rational weights $a,b$ so that equality holds in \eqref{eq:wt}. Then $(X,g)$ is homogeneous if and only if $\mathcal E$ is Zariski dense in $\overline X$.
\end{theorem}

\subsection{Centers of codimension two}

To apply Theorem \ref{rigid}, we study the order of vanishing of $R$ along certain subvarieties of $X \times \overline X$ determined by the logarithmic derivative $\partial_q\log f$. Choose rational frames of $-K_X$ and $-K_{\overline X}$ and rational coordinates on $\overline X$ with generically independent differentials. Put $y = \partial_q\log f$ and consider the rational map
\begin{equation}\label{eq:polar-map}
    \begin{aligned}
        X \times \overline X & \dashrightarrow \PP^n \times \overline X, \\
        (x,q) & \longmapsto ([1:y_1:\cdots:y_n],q).
    \end{aligned}
\end{equation}
By \eqref{eq:basic}, the map \eqref{eq:polar-map} is dominant and generically finite. On a resolution of the closure of its graph, let $E$ be a prime divisor mapping onto the hyperplane at infinity $\PP^{n-1} \times \overline X$. Its image under the projection to $X \times \overline X$ is called the center of $E$ and is denoted by $S$. Let $D = \operatorname{div} R$ and write $\ord_S f$ for the order of vanishing of $f$ along $S$ at a general smooth point. For $q \in \overline X$, put
\[
    D_q = D|_{X \times \{q\}} \text{ and } S_q = \{x \in X \mid (x,q) \in S\}.
\]
Since $R(\bar q,q) \neq 0$, no fiber $X \times \{q\}$ is contained in $D$.

\begin{theorem}\label{thm:two}
Suppose that $n \geq 2$ and $\codim_{X \times \overline X} S = 2$. Then, $S$ is contained in a component of $D$ of multiplicity at least two. Hence, $D_q$ is nonreduced at every point of $S_q$. Moreover,
\[
    3 \leq \ord_S f \leq n + 2.
\]
If $\ord_S f = n + 2$ or $n = 3$, then $(X,g)$ is homogeneous.
\end{theorem}

For $n = 3$, Corollary~\ref{cor:range} and Theorem~\ref{thm:two} imply that if $(X,g)$ is inhomogeneous, then every center $S$ has codimension three. By Lemma~\ref{lem:dom}, the projections $S \to X$ and $S \to \overline X$ are dominant. Thus, $S$ is locally the graph of a biholomorphism near a general point. The remainder of the proof of Theorem~\ref{main} consists in ruling out this case.

\subsection{Previous results}

In complex dimension one, Calabi's classification and rigidity theorems \cite{Cal} imply that a complete connected K\"ahler--Einstein curve admits a K\"ahler immersion into $\PP^N$ if and only if it is holomorphically isometric to $(\PP^1,m g_{\FS})$ for some integer $1 \leq m \leq N$. Up to a projective unitary transformation, the immersion is the degree-$m$ Veronese embedding followed by the standard inclusion $\PP^m \hookrightarrow \PP^N$. In complex dimension two, Caib\u{a}r and Loi \cite[Theorem~1.1]{LC26} proved that every compact connected projectively induced K\"ahler--Einstein surface is holomorphically isometric to either $(\PP^2,m g_{\FS})$ or $(\PP^1 \times \PP^1,m(g_{\FS} \oplus g_{\FS}))$ for some positive integer $m$.

Several special cases of the conjecture follow from earlier classification results. In complex dimension at least two, the only compact K\"ahler--Einstein submanifolds of complex projective space of codimension at most two are, up to projective unitary equivalence, linear subspaces and standard quadrics in linear subspaces, both of which are homogeneous with respect to the induced metric. The hypersurface case was established by Smyth \cite{Smy} and Chern \cite{Ch}. In codimension two, Matsuyama \cite{Mat} treated surfaces and Tsukada \cite{Tsu} treated arbitrary dimensions $n \geq 2$. See also Hulin \cite[Theorem~8.1]{H96} for the local classification. Hano \cite{Han} obtained the same classification for complete intersections of arbitrary codimension. As Di Scala and Sombra \cite{DS} point out, Ogiue's Problem~7 \cite{Og} can be regarded as a predecessor of the conjecture. Ogiue asked whether every irreducible or Einstein K\"ahler submanifold of complex projective space with parallel second fundamental form is locally holomorphically isometric to a linear subspace, a quadratic Veronese submanifold, or a complex quadric. Following partial results of Nakagawa \cite{Nak}, Nakagawa and Takagi \cite{NT} classified complete K\"ahler submanifolds of complex projective space with parallel second fundamental form, all of which are homogeneous.

\begin{remark}\label{rem:parallel}
The only nontrivial products in Matsuyama's proposed classification of compact K\"ahler--Einstein submanifolds of complex projective space \cite[p.~41]{Mat09} are of the form $\PP^{n_0} \times \PP^{n_0}$. However, the Segre embedding $(\PP^1)^3 \hookrightarrow \PP^7$ induces the K\"ahler form $\omega = \sum_{i = 1}^3 \operatorname{pr}_i^*\omega_{\FS}$, which satisfies $\Ric(\omega) = 2\omega$.
\end{remark}

Other classification results rely on symmetry assumptions on the metric. A K\"ahler metric is called \emph{rotation-invariant} if it admits a local K\"ahler potential depending only on $|z_1|^2,\ldots,|z_n|^2$ in holomorphic coordinates centered at some point. If the potential can be chosen to depend only on their sum, the metric is called \emph{radial}. Salis \cite[Theorem~1.2]{Sal17} classified rotation-invariant projectively induced K\"ahler--Einstein metrics in dimension $n \geq 2$ and codimension at most three. Up to local holomorphic isometry, the only possibilities are $(\PP^n,g_{\FS})$, $(\PP^2,2g_{\FS})$, and $(\PP^1 \times \PP^1,g_{\FS} \oplus g_{\FS})$. Under the same symmetry assumption, Manno and Salis \cite[Theorem~1.6]{MS22} removed the codimension restriction in dimension two and obtained $(\PP^2,m g_{\FS})$ and $(\PP^1 \times \PP^1,m(g_{\FS} \oplus g_{\FS}))$ for positive integers $m$. In the radial case, Loi, Salis and Zuddas \cite[Theorem~1.1]{LSZ} proved that every projectively induced extremal K\"ahler metric is locally holomorphically isometric to $(\PP^n,m g_{\FS})$ for some positive integer $m$.

In the toric setting, Arezzo, Loi and Zuddas \cite[Proposition~4.2]{ALZ} established the conjecture in dimension at most four for immersions defined by complete linear systems. Manno and Salis \cite[Theorem~1.1]{MS26} showed that for $n \leq 6$, a projectively induced K\"ahler--Einstein metric is locally a product of positive multiples of Fubini--Study metrics if it admits an effective Hamiltonian action of $\mathbb T^n$ by holomorphic isometries with a fixed point. Di Scala and Sombra \cite[Corollary~1.3]{DS} proved that a centrally symmetric toric Fano manifold admits a projectively induced K\"ahler--Einstein metric if and only if it is a product of projective lines. Huang \cite[Theorem~B]{Hua} settled the toric case in arbitrary dimension by showing that every compact toric K\"ahler--Einstein manifold $(X,g)$ admitting a K\"ahler immersion into $\PP^N$ is holomorphically isometric to $\prod_{j = 1}^{k_X} (\PP^{n_j},m_j g_{\FS})$, where the $m_j$ are positive integers and $(n_j + 1)/m_j$ equals the Einstein constant of $g$ for every $j$.

\subsection{The threefolds and their polarizations}

Theorem~\ref{main} also determines the possible polarizations.

\begin{corollary}\label{models}
Let $(X',g)$ be as in Theorem~\ref{main} and $\iota \colon X' \to \PP^N$ be a K\"ahler immersion. Set $L = \iota^*\OO_{\PP^N}(1)$. Then, $X'$ can be biholomorphically identified with one of the manifolds $X$ in the following table so that $L \simeq L_0^{\otimes m}$ and $g = m g_0$ for some positive integer $m$. The last column gives the integer $r_X$ such that $-K_X \simeq L_0^{\otimes r_X}$.
\[
    \begin{array}{@{}llll@{}}
        \toprule
        X & L_0 & g_0 & r_X \\
        \midrule
        \PP^3 & \OO(1) & g_{\FS} & 4 \\
        Q^3 & \OO_{Q^3}(1) & g_{\FS}|_{Q^3} & 3 \\
        \PP^1 \times \PP^2 & \OO(2,3) & 2g_{\FS} \oplus 3g_{\FS} & 1 \\
        (\PP^1)^3 & \OO(1,1,1) & g_{\FS} \oplus g_{\FS} \oplus g_{\FS} & 2 \\
        F(1,2;3) & \OO(1,1)|_{F(1,2;3)} &
        (g_{\FS} \oplus g_{\FS})|_{F(1,2;3)} & 2 \\
        \bottomrule
    \end{array}
\]
Here, $Q^3 \subset \PP^4$ is the smooth quadric $\sum_{i = 0}^4 Z_i^2 = 0$ and $F(1,2;3) \subset \PP^2 \times (\PP^2)^*$ is the incidence variety of points and lines in the projective plane. Conversely, each $(X,m g_0)$ admits a K\"ahler embedding inducing the polarization $L_0^{\otimes m}$.
\end{corollary}

\begin{proof}
By Theorem~\ref{main}, the $(1,0)$-parts of the infinitesimal holomorphic isometries generate $T_{X'}$, so $T_{X'}$ is nef. Since the Einstein constant $\lambda$ is positive by Hulin's theorem \cite{H}, $X'$ is Fano. The classification of Fano threefolds with nef tangent bundle \cite{CP} gives the five manifolds in the table. See also Demailly \cite[Introduction and discussion following Conjecture~3.7]{Dem}, who attributes this classification to Campana and Peternell and to Zheng. The hyperplane classes of the ambient projective spaces restrict to a basis of $\operatorname{Pic}(X)$. For the quadric and the incidence variety, this follows from the Lefschetz hyperplane theorem. Adjunction and $K_{Y \times Z} \simeq K_Y \boxtimes K_Z$ give the last column. Since $c_1(-K_X) = \lambda c_1(L)$ and $L_0$ is primitive, we obtain $L \simeq L_0^{\otimes m}$ for some positive integer $m$ and $\lambda = r_X/m$.

The metrics $g_0$ in the table are induced by the standard embeddings of $\PP^3$ and $Q^3$, the Segre--Veronese embedding associated with $\OO(2,3)$ for $\PP^1 \times \PP^2$, the Segre embedding of $(\PP^1)^3$, and the restriction of the Segre embedding to $F(1,2;3)$, respectively. In each case, the K\"ahler form $\omega_0$ of $g_0$ represents $2\pi c_1(L_0)$ and is invariant under a transitive compact group $G$ of holomorphic automorphisms. By the $\partial\bar\partial$-lemma, $\Ric(\omega_0)-r_X\omega_0 = \ii\partial\bar\partial h_G$ for some smooth real-valued function $h_G$. Writing $d\mu_G$ for the normalized Haar measure on $G$, we have
\[
    \Ric(\omega_0)-r_X\omega_0 = \int_G \gamma^*(\Ric(\omega_0)-r_X\omega_0)\,d\mu_G(\gamma) = \ii\partial\bar\partial\int_G h_G \circ \gamma\,d\mu_G(\gamma) = 0,
\]
where the last equality follows from transitivity. Composing with the degree-$m$ Veronese embedding replaces $L_0$ by $L_0^{\otimes m}$ and $\omega_0$ by $m\omega_0$ since
\[
    \ii\partial\bar\partial\log\|\mathbf{s}^{\otimes m}\|^2
    = m\ii\partial\bar\partial\log\|\mathbf{s}\|^2.
\]
Thus, $\Ric(m\omega_0) = \Ric(\omega_0) = (r_X/m)(m\omega_0)$. After rescaling $g$ and $m g_0$ by $r_X/m$, their K\"ahler forms represent $2\pi c_1(X)$, so Bando--Mabuchi theorem \cite{BM} gives a holomorphic isometry between $(X',g)$ and $(X,m g_0)$. Since $\operatorname{Pic}(X)$ is torsion-free and $-K_X \simeq L_0^{\otimes r_X}$, every automorphism of $X$ preserves $L_0$.
\end{proof}

Corollary~\ref{models} also yields a local classification under either of the following hypotheses. Recall that two K\"ahler metrics defined near a point determine the same germ if they agree on a smaller neighborhood.

\begin{corollary}\label{germ}
Let $(X', g, p)$ be a germ of a projectively induced K\"ahler--Einstein threefold. If its Einstein constant is nonnegative or it admits a nonzero real holomorphic Killing field, then it is holomorphically isometric to the germ of $(X, m g_0)$ at some point of $X$, where $(X, g_0)$ is as in Corollary~\ref{models} and $m$ is a positive integer.
\end{corollary}

\begin{proof}
If the Einstein constant is nonnegative, Hulin's continuation theorem \cite[Proposition~4.5]{H96} extends the germ at $p$ to a complete connected projectively induced K\"ahler--Einstein threefold, which is compact by Arezzo, Li and Loi \cite[Corollary~1.7]{ALL}. If $g$ admits a nonzero local real holomorphic Killing field at $p$, the existence of such a compact continuation follows directly from Salis \cite[Corollary~6.3]{Sal26}. In either case, the conclusion follows from Corollary~\ref{models}.
\end{proof}

\subsection{The necessity of weights}

Even on a homogeneous threefold, equality in Theorem~\ref{rigid} may fail at every pair if all the weights are equal.

\begin{example}\label{ex:flag}
Consider $X = F(1,2;3)$ with the metric induced by the Segre embedding. A flag in $X$ consists of the line spanned by $v$ and the plane annihilated by $\boldsymbol{\alpha}$, subject to $\boldsymbol{\alpha}(v) = 0$. The Hermitian inner product on $\C^3$ identifies $\overline X$ with the dual flag variety. Represent a dual flag by a covector $\boldsymbol{\beta}$ and a vector $v'$ with $\boldsymbol{\beta}(v') = 0$. The squared norm of the Segre lift $v \otimes \boldsymbol{\alpha}$ polarizes to $\boldsymbol{\beta}(v)\boldsymbol{\alpha}(v')$. The Einstein constant is two, so Lemma~\ref{lem:kernel} gives $f = \boldsymbol{\beta}(v)^2\boldsymbol{\alpha}(v')^2$ up to a holomorphic unit. Both pairings vanish simply. Indeed, each zero divisor is the pullback of the smooth incidence divisor by a product of two submersions, the point and line projections. Hence $\ord_{(p,q)} f \leq 4$ at every $(p,q) \in X \times \overline X$, whereas the bound in \eqref{eq:wt} is six for unit weights. The inequality remains strict for any common weight.

To attain equality, fix $q \in \overline X$ and choose an orthonormal basis of $\C^3$ in which $q$ is represented by $v' = (1,0,0)$ and $\boldsymbol{\beta} = (0,0,1)$. On the affine charts where $v_1 = \boldsymbol{\alpha}_3 = 1$ and $v'_1 = \boldsymbol{\beta}_3 = 1$, the incidence relations $\boldsymbol{\alpha}(v) = \boldsymbol{\beta}(v') = 0$ give the local parametrizations
\[
    \begin{aligned}
        v & = (1,z_1,z_3), & \boldsymbol{\alpha} & = (z_1z_2-z_3,-z_2,1), \\
        v' & = (1,u_1,u_3), & \boldsymbol{\beta} & = (u_1u_2-u_3,-u_2,1).
    \end{aligned}
\]
Let $p \in X$ be the point corresponding to $\mathbf{z} = 0$. Then,
\[
    \begin{aligned}
        \boldsymbol{\beta}(v) & = z_3-u_3-u_2(z_1-u_1), \\
        \boldsymbol{\alpha}(v') & = u_3-z_3+z_2(z_1-u_1).
    \end{aligned}
\]
Both polynomials are weighted homogeneous of degree two for $a = b = (1,1,2)$. Hence $\wt_{a,b} f = 8$, attaining equality in \eqref{eq:wt}.
\end{example}

\subsection{Outline of the proofs}

In Section~\ref{sec:global}, we prove Theorem~\ref{rigid}. A scaling argument applied to \eqref{eq:basic} gives \eqref{eq:wt}. To study the case of equality, we use the weighted Poincar\'e inequality to prove concavity of the logarithm of a volume integral. Equality at $(p,q)$ gives a circle action on $\overline X$ by holomorphic isometries fixing $q$ such that all weights of the isotropy representation at $q$ are positive. Such points $q$ lie in finitely many closed complex orbits of the holomorphic isometry group. Hence, Zariski density forces transitivity. Conversely, the root space decomposition provides weights attaining equality when $(X,g)$ is homogeneous.

To establish equality in \eqref{eq:wt}, we study the order of vanishing of $f$ along the center $S$. Section~\ref{sec:infty} establishes bounds on this order and settles the case of codimension one. In Section~\ref{sec:res}, a residue calculation rules out isolated singularities of general transverse slices of $D$ along $S$ when $\codim S \geq 2$. Section~\ref{sec:two} uses this observation to prove Theorem~\ref{thm:two}.

If $n = 3$ and $(X,g)$ is inhomogeneous, then $S$ has codimension three and is locally the graph of a biholomorphism near a general point. Sections~\ref{sec:multiple-roots}--\ref{sec:local-equations} reduce the problem to the study of a family of plane curves defined by a Weierstrass cubic. In Section~\ref{sec:split}, we derive a contradiction from the polarized Einstein equation, completing the proof of Theorem~\ref{main}.

\section{Weighted orders of vanishing and closed orbits}\label{sec:global}

\subsection{Construction of the anticanonical section}

For $(X,g)$ as in Section~\ref{intro}, write $\Ric(\omega) = \lambda\omega$ for the Einstein equation. After replacing $\PP^N$ by the projective span of $\iota(X)$, let $s_0,\ldots,s_N$ be the sections of $L = \iota^*\OO_{\PP^N}(1)$ corresponding to a unitary system of homogeneous coordinates. Polarizing the squared norm of a local lift $\mathbf{s}$ of $\iota$ defines the global section
\[
    P_L(x,q) = \sum_{i = 0}^N s_i(x)\overline{s_i}(q)
    \in H^0(X \times \overline X,L \boxtimes \overline L).
\]
By Hulin's theorem \cite{H}, $\lambda > 0$, so $X$ is Fano. In particular, $X$ is projective and $\iota$ is algebraic.

\begin{lemma}\label{lem:kernel}
The polarization of $(\det(g_{i\bar j}))^{-1}$ defines a holomorphic section $R$ of $(-K_X)\boxtimes(-K_{\overline X})$ satisfying \eqref{eq:basic}. For suitable positive integers $A$ and $B$ with $\lambda = A/B$, there is an isomorphism $(-K_X)^B \simeq L^A$ under which
\begin{equation}\label{eq:power}
    R^B = c_{L}P_L^A \text{ for some } c_{L} > 0.
\end{equation}
\end{lemma}

\begin{proof}
Since $c_1(-K_X) = \lambda c_1(L)$, we have
\[
    \lambda
    = \frac{\int_X c_1(-K_X) \wedge c_1(L)^{n-1}}
    {\int_X c_1(L)^n}
    \in \Q,
\]
as both integrals are integers and $L$ is ample. Write $\lambda = A/B$. The metric on $-K_X$ induced by $g$ has curvature $\lambda\omega$, and the pullback of the Fubini--Study metric on $\OO_{\PP^N}(1)$ has curvature $\omega$. Thus the Chern connection on $(-K_X)^B \otimes L^{-A}$ is flat. By the Bonnet--Myers theorem, $\pi_1(X)$ is finite since $\Ric(\omega) > 0$. The holonomy group of this connection is therefore finite. Multiplying $A$ and $B$ by its order gives trivial holonomy. A parallel unit section is holomorphic and gives an isometric isomorphism $(-K_X)^B \simeq L^A$.
In local coordinates, put
\[
    f = \frac{1}{\det(\partial_x\partial_q\log P_L)}.
\]
Let $P_L'$ denote the local representative of $P_L$ with respect to another choice of coordinates $(x',q')$ and local frames of $L$ and $\overline L$. Since each transition function depends only on $x$ or $q$, the chain rule gives
\[
    \partial_{x'}\partial_{q'}\log P_L'
    = \left(\frac{\partial x}{\partial x'}\right)^t
    (\partial_x\partial_q\log P_L)
    \frac{\partial q}{\partial q'}.
\]
Therefore, $f$ defines a meromorphic section $R$ of $(-K_X) \boxtimes (-K_{\overline X})$ whose restriction to the real diagonal is $(\det(g_{i\bar j}))^{-1}$ in conjugate coordinates. On the real diagonal, the local representatives of $R$ and $P_L$ are the inverse squared norms of the corresponding frames of $-K_X$ and $L$. Hence $R^B$ and $P_L^A$ agree there under the isomorphism above and its conjugate. The real diagonal is maximally totally real in $X \times \overline X$, so analytic continuation gives \eqref{eq:power} with $c_L = 1$. The holomorphicity of $R$ then follows from that of $R^B$ and the normality of $X \times \overline X$. Finally, on $\{P_L \neq 0\}$, equation~\eqref{eq:power} implies that $M = \lambda\partial_x\partial_q\log P_L$ and $f\det M = \lambda^n$ in coordinate frames. The second identity extends meromorphically across $\{P_L = 0\}$. As above, changing the local frames of $-K_X$ and $-K_{\overline X}$ leaves $M$ unchanged and multiplies $f$ by a holomorphic unit. Hence, \eqref{eq:basic} holds in any such frames.
\end{proof}

\subsection{Concavity of the logarithm of a volume integral}

The choice of a basis adapted to the weighted order of vanishing is motivated by the one-sided volume estimate of Rubinstein, Tian and Zhang \cite{RTZ}. The computation of the normal component below follows Takahashi \cite[proof of Corollary~1.1]{Takahashi}.

\begin{proof}[Proof of the inequality and sufficiency in Theorem~\ref{rigid}]
We prove \eqref{eq:wt} and deduce homogeneity from Zariski density of $\mathcal E$. Fix $(p,q) \in X \times \overline X$. Denote by $\nu_a$ and $\nu_b$ the orders at $p$ and $q$ with weights $a = (a_1, \ldots, a_n)$ and $b = (b_1, \ldots, b_n)$, respectively. For sections we may use any local holomorphic frame, since a unit has weighted order zero. Clear denominators in $a$ and $b$ by a common factor and put $A_a = \sum_{i = 1}^n a_i$ and $A_b = \sum_{i = 1}^n b_i$. Set $m_{a,b} = \wt_{a,b} f$ and denote by $G$ the sum of the terms of weight $m_{a,b}$ in $f$. Writing $t^a\mathbf{z} = (t^{a_i}z_i)_i$ and similarly for $t^b\mathbf{u}$, set
\[
    f_t(\mathbf{z},\mathbf{u}) = t^{-m_{a,b}}f(t^a\mathbf{z},t^b\mathbf{u}).
\]
By the chain rule and \eqref{eq:basic},
\[
    f_t\det(\partial_{\mathbf{z}}\partial_{\mathbf{u}}\log f_t)
    = t^{A_a+A_b-m_{a,b}}U(t^a\mathbf{z},t^b\mathbf{u}).
\]
The Taylor expansion of $f_t$ contains only nonnegative powers of $t$, so $f_t$ extends holomorphically to $t = 0$ with $f_0 = G$. Wherever $G \neq 0$, the left-hand side tends to $G\det(\partial_{\mathbf{z}}\partial_{\mathbf{u}}\log G)$. Since $U(0,0) \neq 0$, we obtain $m_{a,b} \leq A_a+A_b$, proving \eqref{eq:wt}. The limit is $U(0,0)$ in the case of equality and zero otherwise. Thus,
\begin{equation}\label{eq:initial-form}
    \wt_{a,b} f = A_a+A_b
    \ \Longleftrightarrow \
    \det(\partial_{\mathbf{z}}\partial_{\mathbf{u}}\log G) \not\equiv 0.
\end{equation}

To study equality in \eqref{eq:wt}, equip $\mathcal{H} = \Span\{\overline{s_0},\ldots,\overline{s_N}\}$ with the Hermitian inner product for which the indicated basis is orthonormal. For each nonnegative integer $h$, put
\[
    \mathcal{H}_h = \{s' \in \mathcal{H} \mid \nu_b(s') \geq h\}.
\]
Since $\mathcal{H}$ is finite-dimensional and $\bigcap_{h \geq 0} \mathcal{H}_h = \{0\}$, we obtain $\mathcal{H}_h = \{0\}$ for all sufficiently large $h$. After a unitary change of homogeneous coordinates, we may assume that the sections $\overline{s_i}$ of weighted order $h$ form an orthonormal basis of the orthogonal complement of $\mathcal{H}_{h+1}$ in $\mathcal{H}_h$ for each $h$. Setting $h_i = \nu_b(\overline{s_i})$, we claim that
\[
    \wt_{a,b} P_L = \min_{0 \leq i \leq N}\{\nu_a(s_i) + h_i\}.
\]
Indeed, for each $h$, the terms of weighted degree $h$ in the Taylor expansions of the sections $\overline{s_i}$ with $h_i = h$ form a linearly independent family of polynomials in $\mathbf{u}$. Otherwise, a nontrivial linear combination of these sections would belong to $\mathcal{H}_{h+1}$, contradicting their choice as an orthonormal basis of its orthogonal complement in $\mathcal{H}_h$. These polynomials remain linearly independent over $\C[\mathbf{z}]$. Taking weighted orders in \eqref{eq:power} gives
\[
    \wt_{a,b} f = \lambda \wt_{a,b} P_L.
\]
Write the conjugate sections as a column $\bar {\mathbf{s}}$ and put $H_q = \operatorname{diag}(h_0,\ldots,h_N)$. For $t_H \in \R$, set $\sigma_{t_H} = e^{t_HH_q}\bar {\mathbf{s}}$ and consider
\[
    \mathcal{Z}(t_H) = \int_{\overline X} e^{-\lambda\psi_{t_H}}\,d\mu_{\overline{X}},
\]
where $d\mu_{\overline{X}}$ denotes the volume form of the conjugate metric, normalized to have mass one, and
\[
    \psi_{t_H} = \log\frac{\|\sigma_{t_H}\|^2}{\|\bar {\mathbf{s}}\|^2}.
\]
Put $\iota_{t_H} = [\sigma_{t_H}]$ and $\omega_{t_H} = \lambda\iota_{t_H}^*\omega_{\FS}$. Each $\iota_{t_H}$ is the conjugate immersion followed by a projective transformation. As $\lambda > 0$, the form $\omega_{t_H}$ is K\"ahler. For the probability measure
\[
    d\mu_{t_H} = \frac{e^{-\lambda\psi_{t_H}}}{\mathcal{Z}(t_H)}\,d\mu_{\overline{X}},
\]
the Einstein equation for the conjugate metric gives, in local coordinates,
\[
    -\ii\partial\bar\partial\log d\mu_{t_H}
    = \lambda\iota_0^*\omega_{\FS} + \lambda\ii\partial\bar\partial\psi_{t_H}
    = \omega_{t_H}.
\]
Here the logarithm is taken of the local density. Thus $F_{t_H} = \log(d\mu_{t_H}/\omega_{t_H}^n)$ satisfies
\[
    \Ric(\omega_{t_H})-\omega_{t_H} = \ii\partial\bar\partial F_{t_H}.
\]
Since $d\mu_{t_H} = e^{F_{t_H}}\omega_{t_H}^n$, Futaki's estimate for the first positive eigenvalue of the weighted $\bar\partial$-Laplacian \cite[p.~344, (1)]{Fut} gives the weighted Poincar\'e inequality
\[
    \operatorname{Var}_{\mu_{t_H}}(h)
    = \int_{\overline X}\left|h-\int_{\overline X}h\,d\mu_{t_H}\right|^2d\mu_{t_H}
    \leq \int_{\overline X}|\bar\partial h|_{\omega_{t_H}}^2\,d\mu_{t_H}
\]
for every smooth real-valued function $h$ on $\overline X$.

Let $Y$ be the holomorphic vector field on $\PP^N$ generated by $H_q$ and put $m_{H_q}([Z]) = Z^*H_qZ/(Z^*Z)$. At $[Z]$, represent tangent vectors by $W \perp Z$ with squared norm $W^*W/(Z^*Z)$. Then $Y$ is represented by $H_qZ-m_{H_q}([Z])Z$, so
\[
    \bar\partial m_{H_q}(\overline W)
    = \frac{W^*H_qZ}{Z^*Z}
    = g_{\FS}(Y,\overline W).
\]
At $Z = \sigma_{t_H}(q')$, differentiating with respect to $t_H$ gives
\[
    \begin{aligned}
        \dot\psi_{t_H}(q') & = 2m_{H_q}([Z]), \\
        \ddot\psi_{t_H}(q') & = 4\left(\frac{Z^*H_q^2Z}{Z^*Z}-m_{H_q}([Z])^2\right)
        = 4|Y([Z])|_{\FS}^2.
    \end{aligned}
\]
Write $Y_{t_H}^{\top}$ and $Y_{t_H}^{\perp}$ for the tangential and normal components of $Y$ along $\iota_{t_H}$. If $e_1,\ldots,e_n$ is an orthonormal basis of $T^{1,0}_{q'}\overline X$ for $\iota_{t_H}^*g_{\FS}$, then $e_1/\sqrt{\lambda},\ldots,e_n/\sqrt{\lambda}$ are orthonormal for $\omega_{t_H}$. Hence,
\[
    |\bar\partial\dot\psi_{t_H}|_{\omega_{t_H}}^2
    = \frac{4}{\lambda}\sum_{i = 1}^n
    |g_{\FS}(Y,\overline{d\iota_{t_H}(e_i)})|^2
    = \frac{4}{\lambda}|Y_{t_H}^{\top}|_{\FS}^2.
\]
Differentiating twice under the integral and applying the weighted Poincar\'e inequality, we obtain
\begin{equation}\label{eq:concave}
    \begin{aligned}
        (\log \mathcal{Z})''(t_H)
        & = \lambda^2\operatorname{Var}_{\mu_{t_H}}(\dot\psi_{t_H})
        - \lambda\int_{\overline X}\ddot\psi_{t_H}\,d\mu_{t_H} \\
        & \leq 4\lambda\int_{\overline X}
        \big(|Y_{t_H}^{\top}|_{\FS}^2-|Y\circ\iota_{t_H}|_{\FS}^2\big)\,d\mu_{t_H} \\
        & = -4\lambda\int_{\overline X}|Y_{t_H}^{\perp}|_{\FS}^2\,d\mu_{t_H} \leq 0.
    \end{aligned}
\end{equation}

To estimate $\mathcal{Z}(\pm t_H)$ as $t_H \to \infty$, consider the polydisks
\[
    \begin{aligned}
        B_q(t_H) & = \{|u_j| \leq e^{-b_jt_H} \text{ for } 1 \leq j \leq n\}, \\
        B_{\bar p}(t_H) & = \{|\bar z_j| \leq e^{-a_jt_H} \text{ for } 1 \leq j \leq n\},
    \end{aligned}
\]
in the local coordinates $\mathbf{u}$ and $\bar {\mathbf{z}}$ centered at $q$ and $\bar p$. Since $\nu_b(\overline{s_i}) = h_i$, every monomial $\mathbf{u}^J$ in the Taylor expansion of $\overline{s_i}$ satisfies $b \cdot J \geq h_i$. Thus, on $B_q(t_H)$,
\[
    |(\sigma_{t_H})_i| = e^{h_it_H}|\overline{s_i}| = O(1).
\]
Similarly, on $B_{\bar p}(t_H)$,
\[
    |(\sigma_{-t_H})_i|
    = e^{-h_it_H}|\overline{s_i}|
    = O\big(e^{-(h_i+\nu_a(s_i))t_H}\big)
    = O(e^{-\wt_{a,b} P_Lt_H}).
\]
The volumes of $B_q(t_H)$ and $B_{\bar p}(t_H)$ are comparable to $e^{-2A_bt_H}$ and $e^{-2A_at_H}$, respectively. Since $\|\bar {\mathbf{s}}\|$ is bounded below by a positive constant on both polydisks and $\lambda > 0$, we obtain
\[
    \begin{aligned}
        \mathcal{Z}(t_H)
        & \geq \int_{B_q(t_H)}
        \left(\frac{\|\bar {\mathbf{s}}\|}{\|\sigma_{t_H}\|}\right)^{2\lambda}
        d\mu_{\overline{X}}
        \geq C_0e^{-2A_bt_H}, \\
        \mathcal{Z}(-t_H)
        & \geq \int_{B_{\bar p}(t_H)}
        \left(\frac{\|\bar {\mathbf{s}}\|}{\|\sigma_{-t_H}\|}\right)^{2\lambda}
        d\mu_{\overline{X}}
        \geq C_0e^{2(\lambda \wt_{a,b} P_L - A_a)t_H},
    \end{aligned}
\]
for some constant $C_0 > 0$ independent of $t_H$. Taking logarithms gives
\begin{equation}\label{eq:integral-bounds}
    \begin{aligned}
        \log \mathcal{Z}(t_H) & \geq -2A_b t_H - O(1), \\
        \log \mathcal{Z}(-t_H) & \geq 2(\lambda \wt_{a,b} P_L - A_a)t_H-O(1).
    \end{aligned}
\end{equation}
Suppose that equality holds in \eqref{eq:wt}. Since $\lambda \wt_{a,b} P_L = A_a+A_b$, the estimates \eqref{eq:integral-bounds} show that $G_H(t_H) = \log \mathcal{Z}(t_H) + 2A_b t_H$ is bounded below on $\R$. By \eqref{eq:concave}, $G_H$ is concave, so it must be constant. In particular, $\log \mathcal{Z}$ is affine. Evaluating \eqref{eq:concave} at $t_H = 0$ now gives
\[
    \int_{\overline X}|Y_0^{\perp}|_{\FS}^2\,d\mu_0 = 0.
\]
The volume form $d\mu_0$ is positive everywhere. By continuity, $Y_0^{\perp}$ vanishes identically, which means that the projective vector field generated by $H_q$ is tangent to the conjugate immersion.

Let $K$ be the identity component of the holomorphic isometry group of $\overline X$. We claim that the $K$-orbits meeting $\mathcal E$ are Zariski closed and finite in number. For $q \in \mathcal E$ choose $p$, coordinates and weights giving equality in \eqref{eq:wt}. By holomorphicity of the projective action, $\ii H_q$ generates $\ii Y$, again tangent to the immersion. The differential of the immersion identifies the tangent bundle of $\overline X$ with a holomorphic subbundle of the pullback tangent bundle, so the field lifts uniquely to a holomorphic vector field. The lifted flow is complete by compactness and lies in $K$ by unitarity of $e^{\ii {\vartheta}H_q}$. The sections vanishing at $q$ form a hyperplane in $\mathcal{H}$, so we may arrange that $h_0 = 0$ and $h_i > 0$ for $i \geq 1$. The flow fixes $q$, since the ambient flow fixes $\iota_0(q)$ and the fibers of $\iota_0$ are discrete. In coordinates given by $n$ of the ratios $\overline{s_i}/\overline{s_0}$, the flow acts diagonally with positive integral weights. Its time-$2\pi$ map is the identity near $q$ and hence on $\overline X$. This defines a circle $C$ in $K$ fixing $q$. 

Let $B_C$ be the infinitesimal action of $C$ on $T_q\overline X$ and $\mathcal{J}$ be the complex structure. The skew-adjoint operator $B_C$ preserves $T_q(Kq)$, which therefore splits into its intersections with the eigenspaces of $B_C^2$. On a complex line of weight $m_C$ we have $B_C = m_C\mathcal{J}$. Positivity of the weights gives $B_C = c_C\mathcal{J}$ on the entire $-c_C^2$ eigenspace of $B_C^2$ for $c_C > 0$. Thus $T_q(Kq)$ is $\mathcal{J}$-invariant. The action is holomorphic, so this holds throughout $Kq$. By Chow's theorem the compact complex submanifold $Kq$ of $\overline X$ is Zariski closed.

For finiteness, fix a maximal torus $T_K$ of $K$. Conjugacy of maximal tori gives $\gamma \in K$ with ${\gamma}C\gamma^{-1} \subset T_K$. The isotropy representation of ${\gamma}C\gamma^{-1}$ at ${\gamma}q$ has the same nonzero weights as that of $C$ at $q$, so ${\gamma}q$ is an isolated fixed point of ${\gamma}C\gamma^{-1}$. The connected orbit $T_K({\gamma}q)$ lies in its fixed locus and hence reduces to $\{{\gamma}q\}$. In particular, ${\gamma}q$ is an isolated fixed point of $T_K$. In exponential coordinates at a fixed point, the fixed locus of $T_K$ is a linear subspace, so its isolated points cannot accumulate. Compactness of $\overline X$ now implies that only finitely many such orbits $Kq$ occur. If $\mathcal E$ is Zariski dense, irreducibility forces one of these orbits to equal $\overline X$. The induced action of $K$ on $X$ given by $\gamma \cdot \bar q = \overline{\gamma \cdot q}$ is then transitive.
\end{proof}

To prove homogeneity, it suffices to establish the reverse inequality in \eqref{eq:wt} for suitable coordinates and weights at pairs $(p,q)$ whose projection to $\overline X$ contains a nonempty open set since every such set is Zariski dense.

\subsection{The converse and a finite jet criterion}

To prove the converse in Theorem~\ref{rigid}, we use the invariance of $R$ under the diagonal action of $K$. As we shall see, if a circle in $K$ fixes $p \in X$ and $q \in \overline X$ with positive weights on both tangent spaces, then equality holds in \eqref{eq:wt} at $(p,q)$ in suitable local coordinates. The following lemma constructs such a circle for every $q \in \overline X$ and gives the bounds on the weights needed in Corollary~\ref{cor:jets}.

\begin{lemma}\label{lem:weights}
Suppose that $(X,g)$ is homogeneous. Then, there exist positive integral weights $a = (a_1,\ldots,a_n)$ with $a_1 = 1$ and $a_{i+1} - a_i \in \{0,1\}$ for $1 \leq i < n$ such that for every $q \in \overline X$, there are a point $p \in X$ and a circle in $K$ fixing $p$ and $q$ with weights $a$ on both $T_pX$ and $T_q\overline X$. If $n \geq 3$, we may choose $a_2 = 1$.
\end{lemma}

\begin{proof}
We first construct a circle fixing $q_0 \in \overline X$ with positive weights. By homogeneity, the orbits of $K$ are open, so $K$ acts transitively on $\overline X$ by connectedness. Since $\overline X$ is Fano, the Borel--Remmert theorem implies that it is a flag manifold. Choose a maximal torus $T_K$ of $K$ fixing $q_0$ and put $\mathfrak t = \operatorname{Lie}(T_K)$. In the root space decomposition of the complexified Lie algebra of $K$ relative to $T_K$ \cite[Ch.~II, \S\S~4--6, and Ch.~IV, \S\S~5--6]{Kna}, we regard each root $\beta$ as a real linear functional on $\mathfrak t$ so that $\exp({\vartheta}A_T)$ acts on the corresponding root space by $e^{\ii \vartheta\beta(A_T)}$. Choose a system of positive roots and a subset $\Pi_M$ of the simple roots such that the weights of the isotropy representation of $T_K$ at $q_0$ are precisely the positive roots whose support meets $\Pi_M$ \cite[\S~2]{LMZ}. Let $w_0$ be the longest Weyl group element and put $\Pi_* = \Pi_M \cup (-w_0)\Pi_M$. Since the simple roots are linearly independent, there exists $A_T \in \mathfrak t$ with $\beta_0(A_T) = 1$ for $\beta_0 \in \Pi_*$ and $\beta_0(A_T) = 0$ for every other simple root. Thus $\beta(A_T)$ is a positive integer for every weight $\beta$ of the isotropy representation at $q_0$. It follows that $\exp(2\pi A_T)$ fixes $q_0$ with identity differential and hence is the identity on $\overline X$. Thus $A_T$ generates a circle $C$ in $K$.

Among the weights of $T_K$ at $q_0$ take $\beta$ maximizing $\beta(A_T)$. Choose a simple root $\beta_0 \in \Pi_M$ in its support. Every root between $\beta_0$ and $\beta$ in the root order still contains $\beta_0$ in its support, hence occurs in the isotropy representation. In the component containing $\beta$, the positive root poset is graded by height minus one \cite[\S~2.2]{Hop}. Each step of a saturated chain from $\beta_0$ to $\beta$ adds a simple root. The values on $A_T$ therefore increase by zero or one, starting at $\beta_0(A_T) = 1$. In nondecreasing order the weights of $C$ are thus $a_1,\ldots,a_n$ with $a_1 = 1$ and $a_{i+1}-a_i \in \{0,1\}$. Suppose the weight one occurs only once for $C$. Then $\Pi_M = \{\beta_0\}$. For each simple root $\beta'$ adjacent to $\beta_0$, the root string property gives a root $\beta_0+\beta'$. Its value on $A_T$ must exceed one, forcing $\beta' = -w_0\beta_0$. Thus $\beta_0$ has at most one neighbor. If there is one, the involution $-w_0$ interchanges the two vertices, which consequently have valency one and roots of equal length. The component of $\beta_0$ has type $A_1$ or $A_2$. At most two positive roots then contain $\beta_0$ in their support, so $n \leq 2$. This proves $a_2 = 1$ for $n \geq 3$.

To obtain $p_0 \in X$ with the same weights for $C$, note that the $T_K$-weights at $\bar q_0 \in X$ are the negatives of those at $q_0$. Take $\gamma_0 \in N_K(T_K)$ representing $w_0$. Since $\gamma_0$ normalizes $T_K$, the point $p_0 = \gamma_0\bar q_0$ is fixed by $T_K$ with weights $-w_0\beta$ as $\beta$ ranges over the $T_K$-weights at $q_0$. Since $-w_0$ permutes the simple roots and preserves $\Pi_*$, we have $(-w_0\beta)(A_T) = \beta(A_T)$, so $C$ has the same weights at $p_0$ and $q_0$. For any $q \in \overline X$, choose $\gamma \in K$ with ${\gamma}q_0 = q$. The circle ${\gamma}C\gamma^{-1}$ fixes $p = {\gamma}p_0$ and $q$ with the required weights.
\end{proof}

\begin{proof}[Proof of necessity in Theorem~\ref{rigid}]
Assume that $(X,g)$ is homogeneous and fix $q \in \overline X$. Choose $p \in X$ and a circle $C \subset K$ as in Lemma~\ref{lem:weights}. By the holomorphic linearization theorem for compact group actions \cite[Theorem~3.1 and Remark~3.2]{Isa}, there are local holomorphic coordinates $\mathbf{z}$ at $p$ and $\mathbf{v}$ at $q$ in which $C$ acts diagonally with weights $a_1,\ldots,a_n$. See H.~Cartan \cite[Ch.~IV, \S~5, p.~80]{Car} for the original argument on bounded domains and Bochner \cite{Boc} for the differentiable case. Since the restriction of $R$ to the real diagonal is determined by the metric, it is $K$-invariant. For each $\gamma \in K$ acting diagonally on $X \times \overline X$, write $\sum_{I,J} d_{IJ}\boldsymbol{\zeta}^I\boldsymbol{\eta}^J$ for a local representative of $\gamma^*R-R$ in conjugate coordinates $(\boldsymbol{\zeta},\boldsymbol{\eta})$ centered at a point of the real diagonal. Restriction to the diagonal gives
\[
    \sum_{I,J} d_{IJ}\boldsymbol{\zeta}^I\bar{\boldsymbol{\zeta}}^J = 0.
\]
Uniqueness of the real-analytic expansion forces every $d_{IJ}$ to vanish. The identity $\gamma^*R = R$ then holds throughout $X \times \overline X$ by analytic continuation.

Recall that $-K_X = \bigwedge^n T^{1,0}X$, and likewise for $\overline X$. The circle thus multiplies the coordinate frame of $(-K_X)\boxtimes(-K_{\overline X})$ by the product of the Jacobian determinants
\[
    \left(\prod_{j=1}^n e^{\ii {\vartheta}a_j}\right)^2
    = e^{\ii {\vartheta}D_a},
\]
where $D_a = 2\sum_{j=1}^n a_j$. In these frames the invariance of $R$ reads
\begin{equation}\label{eq:circle}
    f(e^{\ii {\vartheta}a}\mathbf{z},e^{\ii {\vartheta}a}\mathbf{v})
    = e^{\ii {\vartheta}D_a}f(\mathbf{z},\mathbf{v}),
\end{equation}
where $e^{\ii {\vartheta}a}\mathbf{z} = (e^{\ii {\vartheta}a_j}z_j)_j$. Writing $f(\mathbf{z},\mathbf{v}) = \sum_{I,J}c_{IJ}\mathbf{z}^I\mathbf{v}^J$ and comparing coefficients in \eqref{eq:circle}, we obtain
\[
    c_{IJ}e^{\ii \vartheta a\cdot(I+J)}
    = c_{IJ}e^{\ii {\vartheta}D_a}
\]
for every $\vartheta \in \R$. Differentiating at $\vartheta = 0$ gives $a\cdot(I+J) = D_a$ whenever $c_{IJ} \neq 0$. Since $R \not\equiv 0$, it follows that $\wt_{a,a}f = D_a$, proving equality in \eqref{eq:wt}.
\end{proof}

The restrictions on $a$ in Lemma~\ref{lem:weights} allow us to bound both the degree of the coordinate changes and the order of the jet of $f$ needed to test for homogeneity.

\begin{corollary}\label{cor:jets}
For each pair $(p,q) \in X \times \overline X$, fix arbitrary local coordinates $x$ and $\mathbf{u}$ centered at $p$ and $q$, respectively, and local frames of $-K_X$ and $-K_{\overline X}$. Let $f$ be the corresponding local representative of $R$ and put $r_n = \max\{1,n-2\}$. Then, the metric $g$ is homogeneous if and only if there exist weights $a$ satisfying the conditions of Lemma~\ref{lem:weights}, including $a_2 = 1$ when $n \geq 3$, with the following property. For each $q$ in a Zariski dense subset of $\overline X$, there exist $p \in X$ and polynomial maps $\phi_p,\psi_q \colon \C^n \to \C^n$ of degree at most $r_n$ with $\phi_p(0) = \psi_q(0) = 0$ and invertible Jacobian matrices at the origin, such that
\begin{equation}\label{eq:jet-test}
    [\mathbf{z}^I\mathbf{v}^J]f(\phi_p(\mathbf{z}),\psi_q(\mathbf{v})) = 0
\end{equation}
whenever $a \cdot (I+J) < D_a$.
\end{corollary}

\begin{proof}
We first show that \eqref{eq:jet-test} depends only on the ordinary $(n(n-1)+1)$-jet of $f$ at $(p,q)$ for $n \geq 3$ and the ordinary $(n(n+1)-1)$-jet for $n \leq 2$. Since $a_1 = 1$ and $a_{i+1}-a_i \in \{0,1\}$, we have $1 \leq a_i \leq i$. For $n \geq 3$, the condition $a_2 = 1$ gives $a_i \leq i-1$ for $i \geq 2$. Hence
\[
    |I|+|J| \leq a \cdot (I+J) < D_a
    = 2\sum_{i=1}^n a_i \leq
    \begin{cases}
        n(n-1)+2 & \text{if } n \geq 3, \\
        n(n+1) & \text{if } n \leq 2
    \end{cases}
\]
for every pair of multi-indices occurring in \eqref{eq:jet-test}. Since $\phi_p(0) = \psi_q(0) = 0$, composition with $\phi_p$ and $\psi_q$ cannot decrease the ordinary order of vanishing. Thus, for each choice of weights $a$, the ordinary $(D_a-1)$-jet of $f$ suffices.

Suppose that \eqref{eq:jet-test} holds for a Zariski dense set of $q \in \overline X$. The inverse function theorem gives local coordinates $\mathbf{z}$ at $p$ and $\mathbf{v}$ at $q$ defined by $x = \phi_p(\mathbf{z})$ and $\mathbf{u} = \psi_q(\mathbf{v})$. By \eqref{eq:jet-test},
\[
    \wt_{a,a}\big(f(\phi_p(\mathbf{z}),\psi_q(\mathbf{v}))\big) \geq D_a.
\]
The reverse inequality follows from \eqref{eq:wt}. Thus, $\mathcal E$ is Zariski dense in $\overline X$, so $(X,g)$ is homogeneous by Theorem~\ref{rigid}.

Conversely, assume that $(X,g)$ is homogeneous and choose weights $a$ as in Lemma~\ref{lem:weights}. For each $q \in \overline X$, choose $p \in X$ and equivariant coordinates $\mathbf{z}$ at $p$ and $\mathbf{v}$ at $q$ as in the proof of necessity in Theorem~\ref{rigid}. Write $x = \Phi_p(\mathbf{z})$ and $\mathbf{u} = \Psi_q(\mathbf{v})$. Since changing local frames multiplies the representative of $R$ by a holomorphic unit, \eqref{eq:circle} gives
\[
    \wt_{a,a}\big(f(\Phi_p(\mathbf{z}),\Psi_q(\mathbf{v}))\big) = D_a.
\]

Truncating $\Phi_p$ and $\Psi_q$ at degree $r_n$ suffices for \eqref{eq:jet-test}. Indeed, let $\phi_p$ and $\psi_q$ be the Taylor polynomials through degree $r_n$. Since $r_n \geq 1$, we have $\phi_p(0) = \psi_q(0) = 0$, $D\phi_p(0) = D\Phi_p(0)$ and $D\psi_q(0) = D\Psi_q(0)$, with both differentials invertible. Composition with the inverse coordinate changes gives
\[
    \begin{aligned}
        (\Phi_p^{-1}\circ\phi_p)(\mathbf{z}) & = \mathbf{z} + O(|\mathbf{z}|^{r_n+1}), \\
        (\Psi_q^{-1}\circ\psi_q)(\mathbf{v}) & = \mathbf{v} + O(|\mathbf{v}|^{r_n+1}).
    \end{aligned}
\]
Write $\widetilde\phi = \Phi_p^{-1}\circ\phi_p$ and $\widetilde\psi = \Psi_q^{-1}\circ\psi_q$. Since $a_i \geq 1$ for every $i$, each monomial $\mathbf{z}^I$ or $\mathbf{v}^I$ in the remainders satisfies
\[
    a \cdot I \geq |I| \geq r_n+1.
\]
As $a_i \leq r_n+1$ in both cases, we have $\wt_{a,a}\widetilde\phi_i \geq a_i$ and $\wt_{a,a}\widetilde\psi_i \geq a_i$. Thus, for every pair of multi-indices $I,J$,
\[
    \wt_{a,a}(\widetilde\phi^I\widetilde\psi^J) = \sum_{i=1}^n I_i\wt_{a,a}\widetilde\phi_i + \sum_{i=1}^n J_i\wt_{a,a}\widetilde\psi_i \geq a \cdot (I+J).
\]
Writing $\widehat{f}(\mathbf{z},\mathbf{v}) = f(\Phi_p(\mathbf{z}),\Psi_q(\mathbf{v}))$, we therefore obtain
\[
    \wt_{a,a}\big(f(\phi_p(\mathbf{z}),\psi_q(\mathbf{v}))\big)
    = \wt_{a,a}\big(\widehat{f}(\widetilde\phi(\mathbf{z}),\widetilde\psi(\mathbf{v}))\big)
    \geq \wt_{a,a} \widehat{f}
    = D_a,
\]
which proves \eqref{eq:jet-test} for every $q \in \overline X$.
\end{proof}

\section{The logarithmic derivative and the hyperplane at infinity}\label{sec:infty}

\subsection{The center of a divisor over the hyperplane at infinity}

Recall that $y = \partial_q\log f$ and $M = (D_x y)^t$. By \eqref{eq:basic}, we have $f\det D_x y \in \OO^\times$, so the rational map \eqref{eq:polar-map} is dominant and generically finite. Let $\widetilde X$ be a resolution of the closure of its graph, equipped with its two projections
\[
    X \times \overline X \xleftarrow{\ \mu\ } \widetilde X
    \xrightarrow{\ \nu\ } \PP^n \times \overline X.
\]
Since $\nu$ is proper and surjective, there exists a prime divisor $E$ dominating $\PP^{n-1} \times \overline X$. As in Section~\ref{intro}, put $S = \mu(E)$. Then, $S \subseteq \{R = 0\}$ since for general $q \in \overline X$, the logarithmic derivative $y$ is regular wherever $R$ is nonzero.

To estimate $\ord_S f$, we study how the local inverse branches of \eqref{eq:polar-map} approach $S$ as $y$ tends to infinity.

\begin{lemma}\label{lem:dom}
The center $S$ dominates both $X$ and $\overline X$. Near a general point of $E$, there are inverse branches of the form
\begin{equation}\label{eq:branch}
\begin{aligned}
    x &= x(t,\eta,q) \\
    y &= \eta/t
\end{aligned}
\end{equation}
where $\eta \in \C^n \setminus \{0\}$ and $x$ is holomorphic in $(t^{1/j},\eta,q)$ for some positive integer $j$. The map
\[
    (\eta,q) \longmapsto (x(0,\eta,q),q)
\]
is a submersion onto an open subset of $S$.
\end{lemma}

\begin{proof}
Since $\mu$ and $\nu$ have the same projection to $\overline X$, the choice of $E$ implies that $S$ dominates $\overline X$. In the affine chart at infinity with coordinates $1/y_n$ and $\zeta_i = y_i/y_n$ for $i < n$, the restrictions of $(\zeta,q)$ form local coordinates at a general point of $E$ since $\nu|_E$ is generically finite and hence generically \'etale. Set $j = \ord_E(1/y_n)$ and choose a local defining function $\rho_E$ of $E$ such that $\rho_E^j = 1/y_n$. Near a general point of $E$, the functions $(\rho_E,\zeta,q)$ form local coordinates and the pullback of $f$ is an integral power of $\rho_E$ times a holomorphic unit. 

To prove that $S$ dominates $X$, suppose otherwise. Near a general smooth point of the image of $S$ in $X$, choose holomorphic coordinates $x$ in which this image is contained in $\{x_n = 0\}$. Using the same notation for functions and their pullbacks to $\widetilde X$, consider the one-form
\begin{equation}\label{eq:alpha}
    \alpha_E = \rho_E^j d\log f-dq_n
    - \sum_{i=1}^{n-1}\zeta_i\,dq_i
    = \rho_E^j\sum_{i=1}^n \partial_{x_i}\log f\,dx_i.
\end{equation}
Since $j \geq 1$, the form $\rho_E^j d\log f$ is holomorphic and its pullback to $E$ vanishes. Hence,
\[
    \alpha_E|_E = -dq_n-\sum_{i=1}^{n-1}\zeta_i\,dq_i.
\]
It follows that at a general point of $E$,
\[
    d\rho_E \wedge \alpha_E \wedge (d\alpha_E)^{n-1}
    = (-1)^n(n-1)!\,d\rho_E \wedge dq_n \wedge
    \bigwedge_{i=1}^{n-1}(d\zeta_i \wedge dq_i)
    \neq 0.
\]
On the other hand, the second expression for $\alpha_E$ in \eqref{eq:alpha} shows that every term in $dx_n \wedge \alpha_E \wedge (d\alpha_E)^{n-1}$ contains $n + 1$ differentials among $dx_1,\ldots,dx_n$ and hence vanishes. Since $x_n$ vanishes along $E$, put $m_E = \ord_E x_n > 0$. Then,
\[
    \rho_E\,d\log x_n = m_E\,d\rho_E+\rho_E\,d\log(x_n/\rho_E^{m_E}),
\]
where $x_n/\rho_E^{m_E}$ is a holomorphic unit. Evaluating the identity
\[
    \rho_E\,d\log x_n \wedge \alpha_E \wedge (d\alpha_E)^{n-1} = 0
\]
at a general point of $E$ gives $m_E\,d\rho_E \wedge \alpha_E \wedge (d\alpha_E)^{n-1} = 0$, a contradiction.

To construct the inverse branches, substituting $y = \eta/t$ into the definitions of $\rho_E$ and $\zeta_i$ gives
\[
    \begin{aligned}
        \rho_E & = (t/\eta_n)^{1/j}, \\
        \zeta_i & = \eta_i/\eta_n
        \text{ for } i < n,
    \end{aligned}
\]
after choosing a local $j$-th root of $\eta_n \neq 0$ and a branch of $t^{1/j}$. Since $x$ is holomorphic in $(\rho_E,\zeta,q)$, this gives \eqref{eq:branch}. At $t = 0$, the map $(\eta,q) \mapsto (\zeta,q)$ has rank $2n-1$ and is therefore a submersion onto an open subset of $E$. Composing with $\mu|_E \colon E \to S$, which is a submersion at a general point by generic smoothness, proves the final assertion.

A change of coordinates or frame on $X$ leaves $y$ unchanged, while a change of coordinates or frame on $\overline X$ replaces $y$ by $y' = J_0(q)y+\mathbf{c}_0(q)$ with $J_0(q)$ invertible. Setting $\eta' = J_0(q)\eta+t\mathbf{c}_0(q)$ gives $y' = \eta'/t$ and preserves the submersion property at $t = 0$.
\end{proof}

\subsection{Mixed second derivatives of local defining functions}

Along an inverse branch \eqref{eq:branch}, the covector $t\,d\log f$ on $X \times \overline X$ has components $(t\partial_x\log f,\eta)$. We shall show that its limit is conormal to $S$ and use this fact to estimate the order of vanishing of $f$ in $t$. For this purpose, we first describe the Jacobian of the projection of the conormal bundle of $S$ to $T^*\overline X$.

Put $c_S = \codim S$ and $d_S = n-c_S$. Near a general point of $S$, choose local defining functions $\xi = (\xi_1,\ldots,\xi_{c_S})$ with independent differentials. By Lemma~\ref{lem:dom}, the projections $S \to X$ and $S \to \overline X$ are submersions there. Since $\ker\xi_x$ and $\ker\xi_q$ are the tangent spaces to the fibers of the second and first projections, both have dimension $d_S$ and therefore $\xi_x$ and $\xi_q$ have rank $c_S$.

For a conormal covector $\sum_{i=1}^{c_S} \theta_i\,d\xi_i$ at a point of $S$, put
\vspace{2pt}
\begin{equation}\label{eq:Delta}
    \begin{aligned}
        B_i & = \left.(\xi_i)_{xq}\right|_{\ker\xi_x \times \ker\xi_q}, \\
        \Delta_S(\theta) & = \det\left(\sum_{i=1}^{c_S} \theta_i B_i\right).
    \end{aligned}
\end{equation}
The determinant is taken in bases of the two $d_S$-dimensional kernels and equals $1$ when $d_S = 0$. Under a change of defining functions $\widetilde\xi = \mathsf{A}\xi$ with $\mathsf{A}$ invertible, the terms involving derivatives of $\mathsf{A}$ vanish on $\ker \xi_x \times \ker \xi_q$ along $S$. Hence,
\[
    \widetilde B_i = \sum_{j=1}^{c_S} \mathsf{A}_{ij}|_S B_j,
\]
so the condition $\Delta_S \not\equiv 0$ is independent of the defining functions and the choice of bases.

Since $\xi_x$ has rank $c_S$, the implicit function theorem allows us to choose coordinates $x = (s,\mathbf{r})$ with $s \in \C^{d_S}$ and $\mathbf{r} \in \C^{c_S}$ and take $\xi = \mathbf{r} - \Phi(s,q)$ as defining functions of $S$. In particular, $(s, q)$ are local coordinates on $S$, and $\Phi_q$ has rank $c_S$.

\begin{lemma}\label{centre}
At a general point of $S$, the polynomial $\Delta_S(\theta)$ is not identically zero. Along an inverse branch \eqref{eq:branch}, we have $t\partial_x\log f = O(1)$, and for fixed $q$ we may replace the parameters $\eta$ by $(s,\theta)$, where
\[
    \theta = t\partial_\xi\log f.
\]
In these parameters, $\xi = tV$ with $V$ holomorphic in $(t^{1/j},s,\theta,q)$. Put
\[
    V_0(s,\theta,q) = \lim_{t \to 0} V(t,s,\theta,q).
\]
Let $\kappa$ be the order of vanishing of $f$ in $t$ along the branch and $C_S = C_S(s,\theta,q)$ be its leading coefficient. Then,
\begin{equation}\label{eq:ord}
    f = t^\kappa\big(C_S+O(t^{1/j})\big)
\end{equation}
with $\kappa \geq n + c_S$ and $C_S \neq 0$. Moreover,
\begin{equation}\label{eq:Leg}
    \begin{aligned}
        \theta^t V_0 & = \kappa, \\
        V_0 & = -\nabla_\theta\log C_S,
    \end{aligned}
\end{equation}
and for some nonvanishing holomorphic function $J_S(s,q)$,
\begin{equation}\label{eq:jac}
    \det D_\theta V
    = t^{\kappa-n-c_S}
    \big(J_S(s,q)C_S\Delta_S(\theta)+O(t^{1/j})\big).
\end{equation}
If $S$ is locally the graph of a biholomorphism and the coordinates identify it with $\{x = q\}$, then $t\partial_x\log f \to -\eta$.
\end{lemma}

\begin{proof}
We determine the limit of the covector $t\,d\log f$ along $S$. Indeed, on \eqref{eq:branch}, fix $t$ and differentiate with respect to $(\eta,q)$. Substituting $\partial_q\log f = \eta/t$ in the chain rule gives
\[
    (t\partial_x\log f)^t dx
    = -\eta^t dq+t\,d\log f.
\]
For general parameters the pullback of $f$ is a power of $t^{1/j}$ times a unit. Only the unit contributes to $d\log f$, which thus extends across $t=0$. By Lemma~\ref{lem:dom}, the limiting map $(\eta,q) \mapsto (x(0,\eta,q),q)$ onto $S$ and the projection $S \to X$ are generically submersive. Their composite has rank $n$ at $t=0$, so a nonzero maximal minor of $D_{(\eta,q)}x$ gives $t\partial_x\log f$ as a holomorphic function of $(t^{1/j},\eta,q)$. At $t=0$ the last term vanishes. Surjectivity of the differential of the limiting map now shows that the covector annihilates $TS$. If $S = \{x=q\}$, then $dx=dq$ on $S$, whence $t\partial_x\log f \to -\eta$.

To express the covector in the conormal basis, write
\[
    d\xi = d\mathbf{r}-\Phi_s\,ds-\Phi_q\,dq.
\]
As $\partial_{\mathbf{r}}\log f = \partial_\xi\log f$, the $\mathbf{r}$-component of $t\,d\log f$ is $\theta$. The limiting covector is therefore $\theta^t d\xi$ at $t=0$. Equating its $q$-component to $\eta^t$ gives
\begin{equation}\label{eq:conormal}
    \eta^t = -\theta^t\Phi_q(s,q).
\end{equation}

For fixed $q$ the map $(s,\theta) \mapsto \eta$ in \eqref{eq:conormal} admits a holomorphic right inverse given by the limit of $(s,\theta)$ along \eqref{eq:branch}. Both spaces have dimension $d_S+c_S=n$, so its differential is invertible. To compute its determinant in terms of \eqref{eq:Delta}, write
\[
    \left(\frac{\partial\eta}{\partial(s,\theta)}\right)^t
    =
    \begin{pmatrix}
        -\displaystyle\sum_{i=1}^{c_S} \theta_i\Phi_{i,sq} \\[4pt]
        -\Phi_q
    \end{pmatrix}.
\]
In a basis of $T_q\overline X$ beginning with $d_S$ vectors spanning $\ker\Phi_q$, this matrix is block upper triangular with invertible lower right block. The vectors in $\ker\xi_x$ have the form $(\dot s,\Phi_s\dot s)$, and $\ker\xi_q = \ker\Phi_q$. Hence the upper left block represents $\sum_{i=1}^{c_S}\theta_i B_i$. Up to a nowhere vanishing factor depending only on $(s,q)$, the determinant is $\Delta_S(\theta)$. This proves that $\Delta_S \not\equiv 0$. Applying the inverse function theorem with parameter $t^{1/j}$, we may replace $\eta$ by $(s,\theta)$ for small $t$.

To compute the leading term of $\xi$, expand
\[
    f = t^\kappa\big(C_S(s,\theta,q)+O(t^{1/j})\big)
\]
along the branch. Near general parameters the order $\kappa$ is constant and $C_S$ does not vanish. The inclusion $S \subset \{f=0\}$ implies $\kappa > 0$. With $(s,q)$ fixed, the differential in $(t,\theta)$ satisfies $\theta^t d\xi = t\,d\log f$ by the definition $\theta = t\partial_\xi\log f$. Exterior differentiation gives
\[
    \sum_{i=1}^{c_S} d\theta_i \wedge d\xi_i = dt \wedge d\log f.
\]
Applying both sides to $(\partial_{\theta_i},\partial_t)$ for each $i$ gives
\[
    \partial_t\xi = -\nabla_\theta\log f
    = -\nabla_\theta\log C_S + O(t^{1/j}),
\]
where the coefficients of the powers of $t^{1/j}$ are holomorphic. Integrating with initial condition $\xi = 0$ at $t = 0$ gives
\[
    \xi = -t\nabla_\theta\log C_S + O(t^{1+1/j}).
\]
Thus $V = \xi/t$ is holomorphic in $t^{1/j}$ even at $t = 0$ with $V_0(s,\theta,q) = -\nabla_\theta\log C_S(s,\theta,q)$. Also,
\[
    \theta^t V_0(s,\theta,q)
    = \lim_{t \to 0}\theta^t\partial_t\xi
    = \lim_{t \to 0}t\partial_t\log f
    = \kappa,
\]
which proves \eqref{eq:Leg}.

It remains to bound $\kappa$. For fixed $q$ and $t \neq 0$, the Jacobians of $x = (s,\Phi(s,q)+tV)$ and $y = \eta/t$ are
\[
    \begin{aligned}
        \det\frac{\partial x}{\partial(s,\theta)}
        & = t^{c_S}\det D_\theta V, \\
        \det\frac{\partial y}{\partial(s,\theta)}
        & = t^{-n}\det\frac{\partial\eta}{\partial(s,\theta)}.
    \end{aligned}
\]
The second determinant divided by the first is $\det D_x y = \det M = U/f$ by \eqref{eq:basic}. Hence
\[
    \det D_\theta V
    = \frac{f}{t^{n + c_S}U}
    \det\frac{\partial\eta}{\partial(s,\theta)}.
\]
Substituting the expansion of $f$ and the Jacobian determinant computed from \eqref{eq:conormal} gives \eqref{eq:jac}, since $U|_S$ is a holomorphic unit depending only on $(s,q)$. The left-hand side remains bounded as $t \to 0$, whereas the leading coefficient on the right-hand side is generically nonzero. Hence $\kappa \geq n + c_S$, proving \eqref{eq:ord}.
\end{proof}

The proof of Lemma~\ref{centre} uses only \eqref{eq:basic} and the following local hypotheses. The submanifold $S \subset \{f=0\}$ is smooth, both projections are submersions, and \eqref{eq:branch} admits a solution holomorphic in $(t^{1/j},\eta,q)$ for some positive integer $j$, with $f \neq 0$ for general parameters and $t \neq 0$. The limiting map $(\eta,q) \mapsto (x(0,\eta,q),q)$ is a submersion onto an open subset of $S$. Consequently, Corollary~\ref{cor:range} and Proposition~\ref{prop:codimension-two} also apply under these local hypotheses in the setting of Theorem~\ref{rigid}.

\subsection{Bounds on the multiplicity along the center}

Let $k = \ord_S f$ and denote by $G_k(\xi,s,q)$ the initial form of $f$ in the normal variables, so that
\[
    f = G_k(\xi,s,q) + O(|\xi|^{k+1}).
\]

\begin{corollary}\label{cor:range}
Suppose $n \geq 2$. Then $3 \leq k \leq n + c_S$, and equality in the upper bound implies homogeneity. If $(X,g)$ is inhomogeneous, then
\[
    2 \leq c_S \leq n, 3 \leq k < n + c_S, \text{ and } \rank D_\theta V_0 < c_S.
\]
\end{corollary}

\begin{proof}
At a general point $(p,q_0) \in S$, take $\xi(x,q_0)$ and $-\xi(p,q)$ as the first $c_S$ coordinates on the respective factors, assigning them weight one and giving weight $1/2$ to the remaining coordinates. Every monomial in
\[
    \xi(x,q)-\xi(x,q_0)-\xi(p,q)
\]
involves variables from both factors and therefore has weight at least one. Since $f \in (\xi_1,\ldots,\xi_{c_S})^k$, its weighted order is at least $k$, whereas the sum of all weights is $2c_S + d_S = n + c_S$. Inequality \eqref{eq:wt} thus gives $k \leq n + c_S$. When $k = n + c_S$, equality holds at every pair in a nonempty open subset of $S$ whose projection to $\overline X$ contains a nonempty open set, so Theorem~\ref{rigid} implies homogeneity.

To exclude linear and quadratic terms, note first that \eqref{eq:ord} gives
\[
    \partial_\xi f = \frac{f\theta}{t} = O(t^{\kappa-1}).
\]
The linear term of $f$ in $\xi$ vanishes along $S$. Differentiation of \eqref{eq:branch} with respect to $\eta$ at fixed $(t,q)$ gives $M^{-1} = t(D_\eta x)^t = O(t)$. Now \eqref{eq:basic} yields
\[
    f_{xq}
    = fM + \frac{f_xf_q^t}{f}
    = U\adj(M^{-1}) + \frac{f_xf_q^t}{f}.
\]
Each entry of the adjugate is $O(t^{n-1})$. The remaining term is $O(t^{\kappa-2})$ by Lemma~\ref{centre} and \eqref{eq:branch}. As $n \geq 2$ and $\kappa \geq n + c_S$, both terms tend to $0$, giving $f_{xq} = 0$ on $S$. With the linear term absent, the chain rule reduces to
\[
    f_{xq}|_S = \xi_x^t f_{\xi\xi}|_S\,\xi_q.
\]
Surjectivity of $\xi_x$ and $\xi_q$ now implies $f_{\xi\xi}|_S = 0$, whence $k \geq 3$.

Suppose $(X,g)$ is inhomogeneous, so that $k < n + c_S$. Full rank of $D_\theta V_0$ would imply, by \eqref{eq:jac}, that $\kappa = n + c_S$. Moreover, the image of $\theta \mapsto V_0$ would contain an open subset of $\C^{c_S}$. In particular, $G_k(V_0,s,q)$ would be nonzero for general parameters. On putting $\xi = tV$ in the expansion of $f$ we would obtain $k = \kappa$, contradicting $k < n + c_S$. This also excludes $c_S = 1$, since \eqref{eq:Leg} gives $V_0 = \kappa/\theta$, whose derivative is nonzero.
\end{proof}

Unless otherwise stated, we compute orders and leading coefficients at general parameter values and shrink the parameter domain to keep the leading coefficients nonzero. For a Puiseux series we measure order in the original parameter. On an open set of constant order, all coefficients of lower order vanish identically. Differentiation in the other parameters therefore cannot lower the order.

\section{Residues on transverse slices}\label{sec:res}

Let $S \subset X \times \overline X$ be a subvariety of codimension $c_S$ with $2 \leq c_S \leq n$ and dominant projections. As in Section~\ref{sec:infty}, put $d_S = n-c_S$ and take coordinates $x = (s,\mathbf{r})$ near a general point of $S$ with
\[
    \xi = \mathbf{r}-\Phi(s,q) \text{ and } S = \{\xi = 0\}.
\]
Write $f = F(\xi,s,q)$ and assume that $F$ and $F_\xi$ vanish along $S$. For now $S$ need not be the center of a divisor over the hyperplane at infinity.

For fixed $(s,q)$ the equations $F = F_\xi = 0$ describe the singular locus of the transverse slice. Near a general point of $S$ they also define $\Sing\{f = 0\}$ as a set. Each component of $\{F = F_\xi = 0\}$ containing the germ of $S$ projects onto a neighborhood in the $(s,q)$-space. On a resolution the projection to $(s,q)$ has full rank somewhere by Sard's theorem, hence on a dense open subset of the isomorphism locus. Differentiating $F = 0$ there along lifts of the parameter directions gives $F_s = F_q = 0$ since $F_\xi = 0$. The identities extend by continuity, and components not containing the germ miss a general point of $S$. Throughout this argument we compute the singular locus before passing to the reduced hypersurface. The first assertion below also holds for smooth analytic germs $S$ with submersive projections.

\begin{lemma}\label{lem:residues}
If $\Delta_S \not\equiv 0$, the hypersurface in a general transverse slice has a nonisolated singularity at the origin. Suppose further that $S$ is the center of a divisor $E$ as in Lemma~\ref{lem:dom}, that $n = c_S = 3$ and that the singular locus of the transverse slice has dimension one. Choose a general linear coordinate $z$ on the slice and complete it to coordinates $(z,w)$. There is a branch of singular points of the nearby plane sections $z = \mathrm{constant}$ at whose general point
\[
    F \notin J(F),
\]
where $J(F)$ is the ideal generated by the partial derivatives of $F$ with respect to $w$.
\end{lemma}

\begin{proof}
We may assume that the singular locus of the slice has dimension at most one. Take a general linear change $\xi \mapsto (z,w)$ with constant coefficients and $\Delta_S(1,0) \neq 0$. Applying the same change to $\mathbf{r}$ and $\Phi$, write $\Phi = (\Phi^{(1)},\Phi^{(2)})$ with $\Phi^{(1)}$ scalar. Set $n_w = c_S-1$ and $w = (w_1,\ldots,w_{n_w})$.

\smallskip
\noindent\emph{Critical points on the slices.}
Blow up the ideal generated by the entries of $F_\xi$ on $\{F = 0\}$ with its reduced structure. The components meeting $\{F_\xi \neq 0\}$ form the analytic closure of the graph of
\[
    (\xi,s,q) \longmapsto [F_\xi(\xi,s,q)]
\]
on $\{F = 0,\,F_\xi \neq 0\}$. This closure has dimension at most $d_S + n + c_S - 1$. Since no component lies over $\xi = 0$, the inverse image of $\xi = 0$ has dimension at most $d_S + n + c_S - 2$. Over a general point of $S$ the limiting conormal directions thus form a subset of $\PP^{c_S-1}$ of dimension at most $c_S - 2$. Choose $[d z]$ outside this subset, with $\Delta_S(1,0) \neq 0$ and $z$ nonconstant on every singular curve of the slice. By compactness of $\PP^{c_S-1}$, a neighborhood of $[d z]$ then misses the directions $[F_\xi]$ at nearby points of $\{F = 0,\,F_\xi \neq 0\}$. A singular point of a section with $F_\xi \neq 0$ would require $[F_\xi] = [d z]$. Thus the central section $F(0,w,s,q) = 0$ has an isolated singularity at $0$. For small general $z \neq 0$ the zeros of $F_w$ on $\{F = 0\}$ are exactly the intersections with the singular curves. The gradient of $F(0,w,s,q)$ also has an isolated zero at $0$, since the function would be constant with value $0$ on any critical curve through $0$.

Let $\mathsf{A}_0 \in \operatorname{GL}_{c_S}(\C)$ be the matrix of the change from $\xi$ to $(z,w)$. Include it among the parameters by setting $\boldsymbol{\tau} = (s,q,\mathsf{A}_0)$. Since the origin is an isolated critical point of $w \mapsto F(0,w,s,q)$, the locus $F_w = 0$ is finite over a neighborhood in $(z,\boldsymbol{\tau})$ with constant positive total multiplicity \cite[Ch.~I, Theorem~2.6 and its proof]{GLS}. In particular, the zero section is a component of the reduced critical locus over $z = 0$. Near a general value of $\boldsymbol{\tau}$ we can fix a ball about $w = 0$ containing precisely the roots tending to the origin and none on its boundary.

The critical locus is defined by the $n_w$ equations $F_w = 0$, so each component has at least the dimension of the base. Since the projection is finite, every component dominates the base and is generically \'etale over it after reduction. Take a nonzero holomorphic function on the base vanishing on the branch locus of the reduced cover, the images of pairwise intersections of components and the images of $\{F = 0\}$ on components not contained in $\{F = 0\}$. Removing the highest power of $z$ leaves a unit near $z = 0$ for general $\boldsymbol{\tau}$. On the product of a punctured disk in $z$ and a small polydisk in $\boldsymbol{\tau}$, a loop about $z = 0$ generates the monodromy. For some integer $N_0 \geq 1$ the substitution $z = \sigma^{N_0}$ makes all roots single-valued. Boundedness gives holomorphic extensions across $\sigma = 0$ and permits termwise differentiation of the Puiseux expansions in the parameters. We use the reduced locus only to list the roots. Residues and local algebras are always taken with respect to the original equations $F_{w_1},\ldots,F_{w_{n_w}}$.

If the transverse slice has an isolated singularity, all these roots lie off $\{F = 0\}$ for general $z \neq 0$. In the second part of the lemma, we still need at least one root off $\{F = 0\}$. Here $n = c_S = 3$, so $\pi_{\overline X} \colon S \to \overline X$ is generically finite. Consider the rational map given by the limiting direction of $y$
\[
    E \dashrightarrow \PP(\pi_{\overline X}^*T^*\overline X)
\]
whose composite with the projection to $\PP(T^*\overline X)$ is dominant by the choice of $E$. The displayed map is therefore dominant, since the projective bundles have equal dimension. Restrict to the dense open set of $E$ where the map is \'etale, Lemma~\ref{lem:dom} applies and the pullback of $f$ is a power of a local equation of $E$ times a unit. By Chevalley's theorem the image contains a dense open subset of the projective bundle. By \eqref{eq:conormal} the correspondence between $\eta$ and $\theta$ is a linear isomorphism at a general point of $S$. This gives a dense open set of conormal directions over a general point of $S$. We can choose the first row of $\mathsf{A}_0$ in one of these directions so that $(\theta_z,0)$ belongs to the open set of Lemma~\ref{centre} for some $\theta_z \neq 0$. We can at the same time impose transversality and avoid the proper analytic subsets excluded in constructing the finite cover. Put
\[
    \theta = (\theta_z,0)
\]
on the inverse branch \eqref{eq:branch}. For small $t \neq 0$ the last components of this identity give $F_w = 0$. Also $F \neq 0$ since the limiting parameters belong to $\{C_S \neq 0\}$ in \eqref{eq:ord}. By \eqref{eq:Leg},
\[
    \lim_{t \to 0}\frac{z}{t}
    = \frac{\kappa}{\theta_z} \neq 0.
\]
Writing $t = \sigma_E^j$, we see that $z$ is $\sigma_E^j$ times a unit. Absorbing a $j$-th root of this unit into $\sigma_E$ gives the required branch over $z$.

\smallskip
\noindent\emph{Leading terms of the residues.}
Fix a branch $w = W(z,s,q)$ of $F_w = 0$ with $F \neq 0$ and write
\[
    H_* = \log F(z,W,s,q).
\]
Since $F_w = 0$, the terms involving derivatives of $W$ drop out of the first derivatives of $H_*$. Writing $y^*$ for the restriction of $y^t$ to the branch and differentiating at fixed $x$, we obtain
\[
    y^* = (\partial_q H_*)^t-(H_*)_z \Phi^{(1)}_q,
\]
where $\Phi^{(1)}_q = D_q \Phi^{(1)}$ has one row and $\Phi^{(2)}_q = D_q \Phi^{(2)}$ has $n_w$ rows. In the coordinates $(z,s,w-W)$ the first $1+d_S$ rows of $(D_{(z,s,w-W)}y)^t$ along the branch are $\partial_z y^*$ and the $d_S$ rows $\partial_{s_i}y^*$, denoted collectively by $\partial_s y^*$. Differentiating $(\log F)_w(z,W,s,q) = 0$ with respect to $z$ and $q$ gives the last $n_w$ rows in the form
\[
    (D_w y)^t = -\frac{F_{ww}}{F}(\Phi^{(2)}_q-W_z \Phi^{(1)}_q + W_q).
\]
Since $\det M \neq 0$ by \eqref{eq:basic}, the last $n_w$ rows must be independent. Thus $F_{ww}$ is invertible and the zero of $F_w$ is simple. Because the coordinate change from $x$ to $(z,s,w-W)$ has constant Jacobian determinant, factoring $-F_{ww}/F$ out of the last $n_w$ rows in \eqref{eq:basic} gives
\begin{equation}\label{eq:residue}
    \frac{F^{n_w-1}}{\det F_{ww}}
    = \frac{C_1}{U}
    \det\begin{pmatrix}
        \partial_z y^* \\
        \partial_s y^* \\
        \Phi^{(2)}_q-W_z \Phi^{(1)}_q + W_q
    \end{pmatrix},
\end{equation}
where $C_1 \neq 0$ depends only on the choice of coordinates.

On each branch with $F \neq 0$, write
\[
    F(z,W,s,q) = z^{\alpha_*}(C_* + o(1)),
\]
where $\alpha_* > 0$ is rational and $C_* \neq 0$ is independent of $z$. Keep these finitely many leading coefficients nonzero by restricting the parameters to a common open set as $\mathsf{A}_0$ varies locally. The Puiseux expansion of $W$ has no constant term at $z = 0$ and its coefficients depend holomorphically on the parameters. Consequently, for some $\epsilon > 0$,
\[
    \begin{aligned}
        W & = O(z^\epsilon), & W_z & = O(z^{\epsilon-1}), & W_q & = O(z^\epsilon).
    \end{aligned}
\]
We have $H_* = \alpha_*\log z + \log C_* + O(z^\epsilon)$, whence $H_{*,zz} \sim -\alpha_* z^{-2}$ and $\partial_q H_{*,z} = O(z^{\epsilon-1})$. Since
\[
    \partial_z y^* = (\partial_q H_{*,z})^t-H_{*,zz}\Phi^{(1)}_q,
\]
subtracting $(W_z/H_{*,zz})\partial_z y^*$ from the last block of rows in \eqref{eq:residue} leaves
\[
    \Phi^{(2)}_q + W_q - \frac{W_z}{H_{*,zz}}(\partial_q H_{*,z})^t
    = \Phi^{(2)}_q + O(z^\epsilon).
\]

Now multiply the first row of the determinant in \eqref{eq:residue} by $z^2$ and the next $d_S$ rows by $z$. Passing to the limit gives
\[
    \begin{aligned}
        \lim_{z \to 0} z^2\partial_z y^* & = \alpha_* \Phi^{(1)}_q, \\
        \lim_{z \to 0} z\partial_s y^* & = -\alpha_* \Phi^{(1)}_{sq}.
    \end{aligned}
\]
Eliminating the rows of $\Phi_q$ as in the proof of Lemma~\ref{centre} and invoking \eqref{eq:Delta}, we obtain
\begin{equation}\label{eq:reslead}
    \lim_{z \to 0} z^{2 + d_S}\frac{F^{n_w-1}}{\det F_{ww}}
    = C_2(s,q)\alpha_*^{d_S + 1}\Delta_S(1,0),
\end{equation}
where $C_2(s,q) \neq 0$ depends only on the coordinate change, the restriction of $U$ to $S$, and a nonzero minor of $\Phi_q$. Because the dependence on the branch enters solely through the positive factor $\alpha_*^{d_S + 1}$ and $\Delta_S(1,0) \neq 0$, the sum of these limits over all sheets with $F \neq 0$ above a fixed general $z \neq 0$ is nonzero, counting each Puiseux conjugate once.

\smallskip
\noindent\emph{The sum of the residues.}
By the continuity of the sum of Grothendieck residues \cite[\S~III(a), pp.~369--372]{Griff}, the sum over the zeros of $F_w$ in the ball of the residues of
\[
    \frac{F^{n_w-1}d w_1 \wedge \cdots \wedge d w_{n_w}}{F_{w_1}\cdots F_{w_{n_w}}}
\]
stays bounded as $z \to 0$. At a simple zero the residue is $F^{n_w-1}/\det F_{ww}$, and at any isolated zero it vanishes if $F^{n_w-1} \in J(F)$.

If the singularity of the transverse slice were isolated, the simple zeros off $\{F = 0\}$ would exhaust the residue sum for general $z \neq 0$, contradicting \eqref{eq:reslead} and proving the first assertion. In the second case, we have $c_S = 3$ and $n_w = 2$, so the numerator is $F$, and the residues at the zeros on $\{F = 0\}$ must cancel the nonzero leading term contributed by the zeros off $\{F = 0\}$.

After the substitution $z = \sigma^{N_0}$, the distinct roots are disjoint sections over the punctured parameter space. The direct image of the structure sheaf of the original zero scheme splits there into the summands supported on the respective sections. Since the fibers of the finite projection have constant length and the base is smooth, the direct image and hence its summands are locally free \cite[Ch.~I, Theorems~1.67 and~1.80]{GLS}. The fiber of each summand is the local algebra at the corresponding zero. For cancellation to occur, the class of $F$ must be nonzero in some summand supported on $\{F = 0\}$. Local freeness then gives $F \notin J(F)$ at a general point of the corresponding branch.
\end{proof}

The first assertion of Lemma~\ref{lem:residues} gives the following criterion for codimension-two components of $\Sing D$.

\begin{corollary}\label{cor:trace}
Let $T$ be an irreducible component of $\Sing D$ of codimension two in $X \times \overline X$, and suppose that $T$ dominates both factors. If the singularity in a general transverse slice is isolated, then $\Delta_T \equiv 0$.
\end{corollary}

\section{Centers of codimension two}\label{sec:two}

Let $S \subset \{f = 0\}$ be smooth of codimension $c_S$ and suppose that both projections are submersions. At a general point $(p,q_0) \in S$, take the coordinates and weights used in the proof of Corollary~\ref{cor:range}. Write $s,\mathbf{u}$ for the remaining coordinates, each of weight $1/2$, and put $\widehat{V} = \xi(x,q_0)+\xi(p,q)$. In the expansion of $\xi_i$, the mixed terms of weight one sum to $B_i(s,\mathbf{u})$ by \eqref{eq:Delta}. The initial form $G$ of $f$ therefore has weight $k = \ord_S f$ and is given by
\[
    G = G_k\big(\widehat{V}+(B_i(s,\mathbf{u}))_{i=1}^{c_S},0,q_0\big).
\]
Setting $s = \mathbf{u} = 0$ makes $\partial_x\partial_q\log G$ block diagonal, with blocks $-\Hess_{\widehat{V}}\log G_k$ and $\sum_{i=1}^{c_S}(\partial_{\widehat{V}_i}\log G_k)B_i$. If $k < n+c_S$, \eqref{eq:initial-form} therefore gives
\[
    (-1)^{c_S}\det(\Hess_{\widehat{V}}\log G_k)\,\Delta_S(\nabla_{\widehat{V}}\log G_k) = 0.
\]
If $\Hess_{\widehat{V}}\log G_k$ is generically invertible, then $\nabla_{\widehat{V}}\log G_k$ is dominant, so $\Delta_S \equiv 0$. In particular, when $c_S = 1$ and $k < n+1$, the restricted mixed second derivative $B_1$ is singular, since $\partial_{\widehat{V}}^2\log G_k = -k/\widehat{V}^2$.

We now prove the following local form of Theorem~\ref{thm:two}.

\begin{proposition}\label{prop:codimension-two}
Let $n \geq 2$ and suppose that a smooth submanifold $S \subset X \times \overline X$ of codimension two satisfies the local hypotheses following Lemma~\ref{centre}. Near a general point of $S$, a component of $D$ of multiplicity at least two contains $S$. If $n = 3$, then $(X,g)$ is homogeneous.
\end{proposition}

\begin{proof}
Write $f = F(\xi,s,q)$ as in Section~\ref{sec:res}, where $\xi$ has two components and $d_S = n-2$. By Corollary~\ref{cor:range}, $k = \ord_S f \geq 3$, so $F = F_\xi = 0$ along $S$. Since Lemma~\ref{centre} gives $\Delta_S \not\equiv 0$, the first assertion of Lemma~\ref{lem:residues} forces a general transverse plane curve to have a nonisolated singularity.

Near a general point of $S$, every irreducible component of $\{F = F_\xi = 0\}$ contains the germ of $S$. Since the general fiber over $(s,q)$ has positive dimension at $\xi = 0$, some component strictly contains this germ. By Section~\ref{sec:res}, this component lies in $\Sing D$. Its dimension must therefore be $\dim S + 1 = 2n-1$. At a general point of the resulting hypersurface we can write $f = \widetilde{h}\ell^{m_D}$ with $\widetilde{h}$ a unit and $d \ell \neq 0$. Here $d f = 0$, so $m_D \geq 2$.

\smallskip
\noindent\emph{The initial form in arbitrary dimension.}
Suppose that $(X,g)$ is inhomogeneous. Lemma~\ref{centre} and Corollary~\ref{cor:range} yield
\[
    3 \leq k < n+2 \text{ and } \kappa \geq n+2.
\]
We first show that $G_k$ is the $k$-th power of a linear form at a general point of $S$. Otherwise the map
\[
    \begin{aligned}
        \PP^1 & \dashrightarrow \PP^1, \\
        [\xi] & \longmapsto [\nabla G_k(\xi)]
    \end{aligned}
\]
is nonconstant. Otherwise the derivative of $G_k$ in some nonzero direction would vanish identically, leaving a power of a single linear form. The map $\nabla\log G_k$ has the same projectivization and is homogeneous of degree $-1$, hence dominant. Thus $\Hess_\xi\log G_k$ is generically invertible, contradicting $\Delta_S \not\equiv 0$ by the preceding calculation.

Along \eqref{eq:branch}, the inequality $\kappa > k$ implies $G_k(V_0) = 0$. At fixed $(s,q)$ the image of $V_0$ lies in a line, so $\det D_\theta V_0 = 0$. As $\Delta_S \not\equiv 0$, we deduce from \eqref{eq:jac} that $\kappa > n+2$. Pass from $\xi$ to $(z,w)$ by a general constant linear change as in Section~\ref{sec:res}. Then $G_k$ is a multiple of $(w-\sigma_0 z)^k$ with $\sigma_0(s,q)$ holomorphic, and \eqref{eq:reslead} remains valid under small linear changes of $(z,w)$. Denote by $\mu_S$ the mean of the roots of the Weierstrass polynomial in $w$. We have $\mu_S = \sigma_0 z + O(z^2)$. If all the roots coincided, $F$ would be a unit times $(w-\mu_S)^k$. At any given point of $S$ the limits of $t\partial_\xi\log F$ would then lie on the line spanned by the differential in the normal variables of $w-\mu_S$. Lemma~\ref{centre} excludes this possibility, since $\theta$ ranges over an open set for fixed $(s,q)$. Thus at least two roots are distinct.

To measure the differences between the roots, write the polynomial as $(w-\mu_S)^k+\sum_{i=2}^k c_i(w-\mu_S)^{k-i}$ and set
\[
    p_S = \min_{2 \leq i \leq k} \frac{\ord_z c_i}{i},
\]
where $\ord_z 0 = +\infty$. The tangent cone implies $p_S > 1$, and some coefficient in the sum is nonzero, so $p_S < \infty$. Fix $(s,q)$ and pass to a finite cover to take fractional powers of $z$. The polynomial
\[
    P_0(Y) = \lim_{z \to 0} z^{-kp_S}F(z,\mu_S(z)+z^{p_S}Y)
\]
has degree $k$, vanishing coefficient of degree $k-1$ and a nonzero lower coefficient. It therefore has at least two distinct roots. The roots in $Y$ converge with multiplicities to those of $P_0$, so $p_S$ is the least order in $z$ of a difference between two roots in $w$. The distinct roots of $P_0$ account for at most $k-2$ zeros of $P_0'$, counted with multiplicity. We can thus choose a zero $Y_0$ of $P_0'$ with $P_0(Y_0) \neq 0$.

To compute $\Delta_S(1,\chi)$, vary $\chi$ near $0$ and put $Z = z+\chi w$, $W = w$ and $\widehat F(Z,W) = F(Z-\chi W,W)$. Since $d_\chi = 1+\chi\sigma_0 \neq 0$, the implicit function theorem applied to $\zeta+\chi\mu_S(\zeta) = Z$ gives $\zeta = Z/d_\chi+O(Z^2)$. Substituting $W = \mu_S(\zeta)+Z^{p_S}Y$ gives $z = \zeta-\chi Z^{p_S}Y$ and hence $w-\mu_S(z) = d_\chi Z^{p_S}Y+o(Z^{p_S})$. It follows that
\[
    H_\chi(Z,Y) = Z^{-kp_S}\widehat F(Z,\mu_S(\zeta)+Z^{p_S}Y)
\]
extends holomorphically across the origin in the first variable on a finite cover, with
\[
    P_\chi(Y) = H_\chi(0,Y) = d_\chi^{-kp_S}P_0(d_\chi^{p_S+1}Y),
\]
where we take the branches of the powers of $d_\chi$ that equal $1$ at $\chi = 0$.

Take $\chi$ in a disk about $0$ small enough that the corresponding changes of coordinates remain in the common parameter neighborhood chosen in Section~\ref{sec:res}. Choose a disk $D_\chi$ centered at $Y_\chi = d_\chi^{-p_S-1}Y_0$ so small that its closure contains no other zero of $P_\chi'$ and no zero of $P_\chi$. For general small $Z \neq 0$, the zeros $Y_j$ of $(H_\chi)_Y$ in $D_\chi$ correspond to simple zeros $W_j$ of $\widehat F_W$ outside $\{\widehat F = 0\}$ by Section~\ref{sec:res}. Each branch has $\alpha_* = kp_S$. Substitution in \eqref{eq:reslead} gives
\[
    \lim_{Z \to 0} \frac{Z^n}{\widehat F_{WW}(Z,W_j)}
    = C_2(s,q)(kp_S)^{n-1}\Delta_S(1,\chi) \neq 0.
\]
To see why $C_2$ is independent of $\chi$, note that the change has determinant one. Replacing the first row of $\Phi_q$ by $\Phi_q^{(1)}+\chi\Phi_q^{(2)}$ preserves the chosen maximal minor and both kernels in \eqref{eq:Delta}. In the original bases, $B_z$ thus becomes $B_z+\chi B_w$, while $U|_S$ stays fixed.

Since $\widehat F_{WW} = Z^{(k-2)p_S}(H_\chi)_{YY}$ and the second derivative on the right is bounded, the nonzero limits give $n \geq (k-2)p_S$. For the reverse inequality, sum the residues in $D_\chi$ to obtain
\[
    \sum_j \frac{Z^n}{\widehat F_{WW}(Z,W_j)}
    = \frac{Z^{n-(k-2)p_S}}{2\pi\ii}
    \int_{\partial D_\chi}\frac{dY}{(H_\chi)_Y}.
\]
The integral stays bounded since $(H_\chi)_Y \to P_\chi^{\prime}$ uniformly on $\partial D_\chi$. By the argument principle, the sum tends to the common nonzero limit above multiplied by the multiplicity of $Y_\chi$ in $P_\chi'$. Thus $(k-2)p_S = n$. The individual limits now give
\[
    \frac{1}{C_2(s,q)(kp_S)^{n-1}\Delta_S(1,\chi)}
    = P_\chi''(Y_\chi) = d_\chi^{2-n}P_0''(Y_0) \neq 0.
\]
Since this holds for all $\chi$ near $0$ and $\Delta_S$ is a homogeneous polynomial, we obtain $\Delta_S(\theta_z,\theta_w) = \beta_S(\theta_z+\sigma_0\theta_w)^{n-2}$ with $\beta_S \neq 0$. Replacing $w$ by $w-\sigma_0 z$ changes $B_w$ to $B_w-\sigma_0 B_z$ by \eqref{eq:Delta}, so in the new coordinates
\begin{equation}\label{eq:Delta-linear}
    \Delta_S(\theta_z,\theta_w) = \beta_S\theta_z^{n-2} \text{ with } \beta_S \neq 0.
\end{equation}
Denoting by $B_z$ and $B_w$ the forms in \eqref{eq:Delta} corresponding to $z$ and $w$, respectively, equation~\eqref{eq:Delta-linear} implies for $n > 2$ that $B_z$ is invertible and $\det(\Id + \theta_w B_z^{-1}B_w) = 1$ for every $\theta_w$, so $B_z^{-1}B_w$ is nilpotent.

\smallskip
\noindent\emph{The threefold case.}
Now specialize to $n = 3$. Then $d_S = 1$, so \eqref{eq:Delta-linear} simplifies to $B_w = 0$ and $B_z \neq 0$, while $k$ must be either $3$ or $4$. Because the general transverse plane curve is nonreduced, the discriminant of the Weierstrass polynomial in $w$ vanishes identically in $(z,s,q)$.

\smallskip
\noindent\emph{The case $k = 4$.}
Since $(k-2)p_S = 3$, we have $p_S = 3/2$. After subtracting $\sigma_0 z$, the mean of the roots is $O(z^2)$ and their pairwise differences are $O(z^{3/2})$, so every root is $O(z^{3/2})$. Write the Weierstrass polynomial as
\[
    w^4 + \sum_{i = 0}^3 d_i(z,s,q)w^i.
\]
By the elementary symmetric functions of the roots,
\[
    \ord_z d_i \geq \left\lceil\frac{3(4-i)}{2}\right\rceil \text{ for } 0 \leq i \leq 3,
\]
on an open subset of $S$.

Fix a general point $(p,q_0) \in S$. Take $s$ and $u$ so that $(z(x,q_0),w(x,q_0),s)$ and $(z(p,q),w(p,q),u)$ are local coordinates centered at $p$ and $q_0$, respectively. Give both triples the weights $\mathbf a = (1,3/2,1/2)$. As in Corollary~\ref{cor:range}, a mixed monomial has weight at least $1$. The only such monomial of weight $< 3/2$ is the product of the two complementary coordinates. By \eqref{eq:Delta-linear}, $B_w = 0$, so this product does not occur in $w$. Consequently $z$ has weighted order at least $1$ and $w$ at least $3/2$. The estimates for $d_i$ yield
\[
    \wt_{\mathbf a,\mathbf a} f \geq 6
    = 2(1 + 3/2 + 1/2).
\]
Thus equality in \eqref{eq:wt} holds on a nonempty open subset of $S$ whose projection to $\overline X$ is open, contradicting Theorem~\ref{rigid}.

\smallskip
\noindent\emph{The case $k = 3$.}
The Weierstrass cubic is nonreduced and has at least two distinct roots. Its monic greatest common divisor with its derivative has degree one, so the double root is meromorphic and hence holomorphic by integrality. The simple root is holomorphic by the sum of the roots. Both vanish along $S$. Thus $f$ is a unit times $\ell_1^2\ell_2$ for distinct smooth factors vanishing along $S$. Lemma~\ref{lem:cubic-factors} below gives $\Delta_S \equiv 0$, contrary to Lemma~\ref{centre}.
\end{proof}

The following lemma will also be used in Section~\ref{sec:local-equations}.

\begin{lemma}\label{lem:cubic-factors}
Suppose $n = 3$ and both projections of a smooth codimension-two germ $S \subset X \times \overline X$ are submersions. If $f$ is a unit times $\ell_1^2\ell_2$ for distinct smooth factors vanishing along $S$, then $\Delta_S \equiv 0$.
\end{lemma}

\begin{proof}
Suppose $\Delta_S \not\equiv 0$. Change $\xi = \mathbf{r}-\Phi(s,q)$ to $(z,w)$ as in Lemma~\ref{lem:residues}, choosing a general constant linear transformation so that $\Delta_S(1,0) \neq 0$ and both $w$-derivatives are nonzero. Solving for the roots gives
\[
    F = \widetilde{h}_0(w-\phi_*)^2(w-\phi_*-\delta_0) \text{ with } \delta_0 = z^{p_{\delta}} \widetilde{h}_1(z,s,q),
\]
where $\widetilde{h}_0,\widetilde{h}_1$ are units near a general point of $S$. Here $p_{\delta} \geq 1$ because the two roots agree along $S$.

With $Y = (w-\phi_*)/\delta_0$ the roots become zero and one. Put $\varphi(Y) = Y^2(Y-1)$. In the notation of Section~\ref{sec:res},
\[
    F_w
    = \widetilde{h}_0\delta_0^2\left(
        \varphi'(Y) + \delta_0\frac{(\widetilde{h}_0)_w}{\widetilde{h}_0}\varphi(Y)
    \right).
\]
The simple critical point $2/3$ of $\varphi$ gives, by the implicit function theorem, a branch $Y = 2/3 + O(\delta_0)$. On this branch $F$ has order $3p_{\delta}$ and
\[
    F_{ww} = \widetilde{h}_0\delta_0(2 + O(\delta_0)).
\]
This zero of $F_w$ is simple and lies off $\{F = 0\}$ for general $z \neq 0$. The function $W = \phi_*+\delta_0 Y$ is holomorphic and satisfies $W(0,s,q) = 0$, whence $W = O(z)$, $W_z = O(1)$ and $W_q = O(z)$. The computation leading to \eqref{eq:reslead} now applies with $n_w = d_S = 1$ and yields
\[
    \lim_{z \to 0}\frac{z^3}{F_{ww}}
    = C_2(s,q)(3p_{\delta})^2\Delta_S(1,0) \neq 0.
\]
Comparing orders gives $p_{\delta} = 3$. Replacing $w$ by $w-\phi_*$ and $z$ by $z\widetilde{h}_1^{1/3}$ gives
\[
    f = \widetilde{h}\,w^2(w-z^3)
\]
for a holomorphic unit $\widetilde{h}$. In computing $M$ we continue to differentiate in the original coordinates $x$ and $q$.

\smallskip
\noindent\emph{The constant term of the determinant.}
With $Y = w/z^3$ and $\varphi(Y) = Y^2(Y-1)$ as above, put
\[
    \begin{aligned}
        \widehat{L} & = \frac{\varphi'}{\varphi}, &
        \widehat{H} & = 3(3-Y\widehat{L}), \\
        \widehat{A} & = -\widehat{H}-3Y\widehat{H}', &
        \widehat{B} & = \widehat{H}', \\
        \widehat{C} & = \widehat{L}', &
        \Delta & = \widehat{A}\widehat{C}-\widehat{B}^2.
    \end{aligned}
\]
With $\xi = (z,w)$, the chain rule gives
\[
    M = \xi_x^t
    \begin{pmatrix}
        z^{-2}\widehat{A} & z^{-4}\widehat{B} \\
        z^{-4}\widehat{B} & z^{-6}\widehat{C}
    \end{pmatrix}
    \xi_q
    + z^{-1}\widehat{H} z_{xq}
    + z^{-3}\widehat{L} w_{xq}
    + \partial_x\partial_q\log \widetilde{h}.
\]
Substituting $f = \widetilde{h}z^9\varphi(Y)$ into \eqref{eq:basic} gives
\[
    z^9\varphi(Y)\det M = \frac{U}{\widetilde{h}}.
\]
At fixed $Y$, the right-hand side has a nonzero constant term in $z$ that does not depend on $Y$. We claim that the constant term on the left-hand side lies in the span of the eight functions
\[
    \varphi\{\widehat{L}^3,\,\widehat{B}\widehat{L}^2,\,\widehat{C}\widehat{L},\,\widehat{C}\widehat{L}\widehat{H},\,\widehat{C}\widehat{L}^2,\,Y\widehat{C}\widehat{L}^2,\,\Delta \widehat{H},\,\Delta \widehat{L}\}.
\]

Indeed, by the Cauchy--Binet formula, every minor of the first summand in $M$ is a linear combination of minors of the displayed Hessian matrix with holomorphic coefficients, and all minors of size three vanish. For a minor of size $j_M$ and pole order $\tau_0$, the remaining terms contribute $\widehat{H}^{i_H}\widehat{L}^{i_L}$ with $i_H + i_L \leq 3-j_M$. At fixed $(s,q)$, a Taylor monomial $z^{i_z} w^{i_w}$ in a holomorphic coefficient becomes $z^{i_z + 3i_w}Y^{i_w}$, so contributing to the constant term requires
\[
    i_z = \tau_0 + i_H + 3i_L-9-3i_w \geq 0.
\]
For $j_M = 0,1,2$, the possible values of $\tau_0$ are $\{0\}$, $\{2,4,6\}$, and $\{8\}$, respectively. These cases give the first function, the next five, and the last two in the list. The only contribution with $i_w > 0$ occurs for $(j_M,\tau_0,i_H,i_L,i_w) = (1,6,0,2,1)$.

Set $r = 3Y-2$, $B(r) = r^2+2$ and $C(r) = r^2+3r-1$. Using $\widehat{L} = 2/Y + 1/(Y-1)$ and $\widehat{H} = -3/(Y-1)$, multiplication by $(r+2)^2(r-1)^3$ gives the following polynomials in the same order, up to nonzero constant factors,
\[
    \begin{gathered}
        r^3(r+2)(r-1),\ r^2(r+2)^2,\ r(r+2)(r-1)B,\ r(r+2)B,\\
        r^2B,\ r^2(r+2)B,\ (r+2)^2C,\ r(r+2)C.
    \end{gathered}
\]
If $(r+2)^2(r-1)^3$ were in their span, evaluation at $-2$ and $0$ would give coefficients $0$ and $1$ for the fifth and seventh polynomials, respectively. Subtracting the seventh polynomial and dividing by $r(r+2)$ gives
\[
    \frac{(r+2)^2(r-1)^3-(r+2)^2C}{r(r+2)} = r(r+2)(r-4).
\]
After division, each remaining polynomial is congruent to a constant multiple of $r(r+2)$ modulo $B$, since $r^2(r-1) = rB-r(r+2)$ and $2C = 3r(r+2)-B$. Canceling the unit $r(r+2)$ modulo $B$ would leave $r-4$ congruent to a constant modulo $r^2+2$, which is impossible.
\end{proof}

\begin{proof}[Proof of Theorem~\ref{thm:two}]
Near a general point of $S$, Lemma~\ref{lem:dom} allows us to apply Proposition~\ref{prop:codimension-two}. The prime components of $D$ of multiplicity $\geq 2$ thus cover a nonempty open subset of $S$. By irreducibility of $S$, one of them contains $S$. No fiber $X \times \{q\}$ is contained in $D$, since $R(\bar q,q) \neq 0$. At each $p \in S_q$, a local equation of the component restricts to a nonzero germ vanishing at $p$, and its square divides a local equation of $D_q$. The multiplicity bounds and the equality case follow from Corollary~\ref{cor:range}. Proposition~\ref{prop:codimension-two} settles the case $n = 3$.
\end{proof}

\section{Multiple roots of polynomials with holomorphic coefficients}\label{sec:multiple-roots}

For $n = 3$ we prove Theorem~\ref{main} by contradiction. Suppose $(X,g)$ is inhomogeneous. By Corollary~\ref{cor:range} and Theorem~\ref{thm:two}, every center $S$ has codimension three. Both projections are generically submersive, so $S$ is locally the graph of a biholomorphism near a general point. Transport coordinates $x = (x_1,s,x_3)$ on $X$ to coordinates $q = (q_1,u,q_3)$ on $\overline X$ by this map. In these coordinates the graph $S$ has the local description $S = \{x = q\}$.

\subsection{The determinant at a critical point}

Set $z = x_1-q_1$, $w = x_3-q_3$ and $f = f(z,w,s,q)$. Consider a branch $w = W(z,s,q) = O(z)$ of $f_w = 0$. Write $|_*$ for restriction to this branch. Assume
\[
    f_* = f|_* = z^{\alpha_*}(C_*(s,q) + O(z^\epsilon)),
\]
with $C_*(s,q) \neq 0$, $\alpha_* > 0$, and $0 < \epsilon \leq 1$, where the Puiseux expansions have holomorphic coefficients near general parameters as in Section~\ref{sec:res}. Set $H_* = \log f_*$ and $y^* = (y^t)|_*$. Since $f_w|_* = 0$, differentiating at fixed $x = (x_1,s,x_3)$ in the order $(q_1,u,q_3)$ gives
\[
    y^* = (H_{*,q_1}-H_{*,z},H_{*,u},H_{*,q_3}).
\]
Differentiating $f_w(z,W,s,q) = 0$ gives
\[
    (\partial_w y^t)|_* = \frac{f_{ww}|_*}{f_*}(W_z-W_{q_1},-W_u,-1-W_{q_3}).
\]
Add $W_z$ times the last row of $M$ to the first row and $W_s$ times the last row to the second. Those two rows become the total derivatives of $y^*$ in $z$ and $s$, and \eqref{eq:basic} becomes
\begin{equation}\label{eq:critical-determinant}
    U|_* = f_{ww}|_*
    \det\begin{pmatrix}
        H_{*,zq_1}-H_{*,zz} & H_{*,zu} & H_{*,zq_3} \\
        H_{*,sq_1}-H_{*,sz} & H_{*,su} & H_{*,sq_3} \\
        W_z-W_{q_1} & -W_u & -1-W_{q_3}
    \end{pmatrix}.
\end{equation}
By \eqref{eq:critical-determinant}, $f_{ww}|_* \neq 0$ for general $z \neq 0$. Because $H_* = \alpha_*\log z + \log C_* + O(z^\epsilon)$ and $W = O(z)$, multiplying the first row by $z^2$ yields a matrix of the form
\[
    \begin{pmatrix}
        \alpha_* + O(z^\epsilon) & O(z^{1 + \epsilon}) & O(z^{1 + \epsilon}) \\
        O(z^{\epsilon-1}) & \partial_s\partial_u\log C_* + O(z^\epsilon) & O(1) \\
        O(1) & O(z) & -1 + O(z)
    \end{pmatrix}.
\]
Expanding along the first row gives the limit
\begin{equation}\label{eq:critical-limit}
    \lim_{z \to 0}\frac{z^2 U|_*}{f_{ww}|_*}
    = -\alpha_*\partial_s\partial_u\log C_*,
\end{equation}
which immediately implies $\ord_z(f_{ww}|_*) \leq 2$ because $U$ is a unit.

\subsection{Multiplicity along an inverse branch}

Set
\[
    (\rho,\tau,w) = (x_1-q_1,s-u,x_3-q_3).
\]
Let $e \geq 1$ and $0 < l \leq 2e+2$ be rational numbers. For a holomorphic function $\mu_0(\rho,s,q) = O(\rho)$, introduce
\begin{equation}\label{eq:substitution}
    \begin{aligned}
        Z & = \frac{w-\mu_0}{\rho^e}, \\
        f & = \rho^l \widetilde f(\rho,Z,\tau,q), \\
        P(Z,s,q) & = \widetilde f(0,Z,s-u,q).
    \end{aligned}
\end{equation}
Assume that $\widetilde f$ is holomorphic in $(\rho^{1/N_0},Z,\tau,q)$ for some positive integer $N_0$ and that $P$ is a polynomial in $Z$ whose leading coefficient is nonzero near a general point of $S$.

\begin{lemma}\label{double}
If $Z$ is bounded along a general inverse branch \eqref{eq:branch} tending to $S$, then $Z_0 = \lim_{t \to 0} Z$ exists and is a root of multiplicity at least three of the polynomial $Z \mapsto P(Z,u,q)$.
\end{lemma}

\begin{proof}
Lemma~\ref{centre} gives $(\rho,\tau,w) = O(t)$ and $t\partial_x\log f \to -\eta$. For $t \neq 0$ the map $(\eta,q) \mapsto (x(t,\eta,q),q)$ is a local biholomorphism. In particular, neither $\rho$ nor $f$ vanishes identically along a general branch. Work where $\ord_t\rho$ is constant. Then $\rho$ is a power of $t^{1/j}$ times a unit, and a further finite cover in $t$ allows us to take the required roots of $\rho$. On this cover $Z$ is meromorphic and bounded, so its limit $Z_0$ exists. The negative Laurent coefficients vanish for general parameters and hence identically. The constant term $Z_0$ is therefore holomorphic in $(\eta,q)$. Differentiation of \eqref{eq:substitution} in $x_3$ and $s$ gives
\[
    \begin{aligned}
        \frac{\widetilde f_Z}{\widetilde f} & = O(\rho^e/t), \\
        t\partial_s\log f & = t\frac{\widetilde f_\tau}{\widetilde f}-t(\mu_0)_s\frac{f_w}{f}.
    \end{aligned}
\]
The last term is $O(\rho)$ and $t\partial_s\log f$ has nonzero limit for general $\eta$. The derivative in the numerator of the first fraction on the right is bounded, so $\widetilde f \to 0$. Boundedness of $\rho^e/t$ now gives $\widetilde f_Z \to 0$ by the first equation, making $Z_0$ a multiple root of $P(Z,u,q)$.

Suppose $Z_0$ has multiplicity two. Then $\widetilde f_{ZZ} \neq 0$ at the limit point, so the implicit function theorem gives a unique solution of $\widetilde f_Z = 0$ nearby, say $Z = Z_c(\tau,\rho,q)$, holomorphic on the cover. Uniqueness and continuity give $Z_0(\eta,q) = Z_c(0,0,q)$ for all nearby parameters. Put
\[
    \begin{aligned}
        r_c & = Z-Z_c(\tau,\rho,q), \\
        \widehat{h}(\rho,\tau,q) & = \widetilde f(\rho,Z_c(\tau,\rho,q),\tau,q).
    \end{aligned}
\]
Since $\widetilde f_Z$ is $r_c$ times a unit, the bound $\widetilde f_Z/\widetilde f = O(1)$ implies $r_c = O(\widetilde f)$ along the branch. Expanding at $Z = Z_c$ yields
\[
    \widetilde f = \widehat{h} + O(r_c^2) \text{ and } \widetilde f_\tau = \widehat{h}_\tau + O(r_c),
\]
where $\widetilde f_\tau$ is taken at fixed $Z$. In particular, $\widehat{h} \not\equiv 0$ and $\widetilde f/\widehat{h} \to 1$. Since $t\widetilde f_\tau/\widetilde f$ tends to a nonzero limit, $\widehat{h}_\tau/\widehat{h}$ is unbounded. If the leading coefficient in the $\rho$-expansion of $\widehat{h}$ did not vanish at $\tau = 0$ for general $q$, then $\widehat{h}$ would be a power of $\rho$ times a unit. Its logarithmic derivative $\widehat{h}_\tau/\widehat{h}$ would then be bounded. So we can write
\[
    \widehat{h} = \rho^i\big(\tau^{m_{\tau}} \widetilde{C}(\tau,q) + O(\rho^{1/N_0})\big),
\]
where $i \geq 0$ is rational, $m_{\tau} > 0$, and $\widetilde{C}(0,q) \neq 0$.

Apply \eqref{eq:critical-limit} with $z = \rho$ to the critical branch $w = \mu_0 + \rho^e Z_c$. Along this branch,
\[
    f_* = \rho^{l+i}\big((s-u)^{m_{\tau}} \widetilde{C}(s-u,q) + O(\rho^{1/N_0})\big)
    \text{ and }
    f_{ww}|_* = \rho^{l-2e}\widetilde f_{ZZ}|_*.
\]
Since $\widetilde f_{ZZ}|_*$ is a unit and $l \leq 2e+2$, the limit of $\rho^2 U|_*/f_{ww}|_*$ extends holomorphically across $s = u$. For general $s \neq u$, however, \eqref{eq:critical-limit} identifies this limit with
\[
    -(l+i)\partial_s\partial_u\log\big((s-u)^{m_{\tau}} \widetilde{C}(s-u,q)\big)
    = -\frac{m_{\tau}(l+i)}{(s-u)^2} + O(1).
\]
This contradiction excludes a double root.
\end{proof}

\subsection{Mixed second derivatives along a root}

Let $w = W(z,s,q) = O(z)$ be a root of multiplicity less than four of the Weierstrass polynomial of $f$ in $w$. We work near general parameters, where the discriminant of its squarefree part is a power of $z$ times a unit. Thus $W$ is holomorphic in a fixed root of $z$ and the parameters by the Abhyankar--Jung theorem \cite[Proposition~2.1]{PR}. For $z \neq 0$, put $\ell_W = x_3-q_3-W(z,s,q)$. The estimate $W_{q_3} = O(z)$ ensures that both projections of $\{\ell_W = 0\}$ are submersions. Set
\[
    \begin{aligned}
        \beta_1 & = \frac{W_z-W_{q_1}}{1+W_{q_3}}, &
        \beta_2 & = -\frac{W_u}{1+W_{q_3}}.
    \end{aligned}
\]
We have $(\ell_W)_q^t = (1+W_{q_3})(\beta_1,\beta_2,-1)$. After differentiation in $x$, the term from the scalar factor vanishes on the kernel of this row. In the bases $\partial_{x_i}+W_{x_i}\partial_{x_3}$ and $\partial_{q_i}+\beta_i\partial_{q_3}$ for $i = 1,2$, where $x_2 = s$ and $q_2 = u$, the matrix is
\[
    (1+W_{q_3})
    \begin{pmatrix}
        (\beta_1)_z & (\beta_2)_z \\
        (\beta_1)_s & (\beta_2)_s
    \end{pmatrix}.
\]
Its determinant vanishes by the hypersurface case at the beginning of Section~\ref{sec:two}. Thus
\begin{equation}\label{eq:root}
    (\beta_1)_z(\beta_2)_s-(\beta_1)_s(\beta_2)_z = 0.
\end{equation}
In particular, if $W = z\alpha(s,q)+O(z^{1+\epsilon})$ with $0 < \epsilon \leq 1$, then $\beta_1 = \alpha+O(z^\epsilon)$ and $\beta_2 = -z\alpha_u+O(z^{1+\epsilon})$. Since $(\beta_1)_z(\beta_2)_s = O(z^\epsilon)$, the constant term in \eqref{eq:root} gives $\alpha_s\alpha_u = 0$.

\section{The initial form along the graph}\label{sec:graph}

\begin{lemma}\label{lem:log-hessian}
Let $\mathcal{P}$ be a nonconstant complex polynomial in three variables. If $\det\Hess\log \mathcal{P} = 0$, then $\mathcal{P}$ depends on at most two linear forms.
\end{lemma}

\begin{proof}
Set $\Gamma = \nabla\log \mathcal{P}$. By the Jacobian criterion, the components of $\Gamma$ are algebraically dependent. Take a nonzero polynomial $\mathcal{B}$ of least degree satisfying $\mathcal{B}(\Gamma) = 0$ and set $\mathbf{h} = (\nabla \mathcal{B})(\Gamma)$. Then $\mathbf{h} \not\equiv 0$, since any nonzero partial derivative has smaller degree. By symmetry of $D\Gamma$, differentiating the relation yields $D\Gamma\,\mathbf{h} = 0$. The derivation $\mathcal V = \mathbf{h} \cdot \nabla$ annihilates $\Gamma$ and hence also $\mathbf{h}$. For $m_1 > \deg \mathcal{P}$ this gives
\[
    0 = \mathcal V^{m_1} \mathcal{P} = \mathcal{P}(\mathbf{h} \cdot \Gamma)^{m_1},
\]
since $\mathcal V$ annihilates its own coefficients and $\mathcal V \mathcal{P} = \mathcal{P}(\mathbf{h} \cdot \Gamma)$. It follows that $\mathbf{h} \cdot \Gamma = 0$ and
\[
    \Hess(\mathcal{P}^2)\mathbf{h}
    = 2\mathcal{P}^2(D\Gamma+2\Gamma\Gamma^t)\mathbf{h} = 0.
\]
Translate a zero of $\mathcal{P}$ to the origin. Then $\mathcal{P}^2$ has singular Hessian and no terms of degree less than two. By de Bondt \cite[Theorem~2.4\textup{(ii)}]{dB}, in suitable linear coordinates $\mathcal{P}^2$ either depends on at most two variables or has the form $g_1(x_1)+g_2(x_1)x_2+g_3(x_1)x_3$. In the latter case $g_2 = g_3 = 0$, since the degree of a square in each variable is even. In either case a nonzero constant direction annihilates $\mathcal{P}^2$, hence also $\mathcal{P}$. This property is invariant under translation.
\end{proof}

\begin{proposition}\label{prop:pure}
Suppose that $(X,g)$ is inhomogeneous. At a general point of $S$, the initial form $G_k$ of $f$ in the normal variables is the $k$-th power of a linear form.
\end{proposition}

\begin{proof}
In the coordinates of Section~\ref{sec:multiple-roots}, put $\xi = x-q$. Given positive rational weights $\mathbf a = (a_1,a_2,a_3)$, let $m_{\mathbf a}$ be the least weight of a monomial in $\xi$ whose coefficient in $f$ is nonzero as a germ in $q$. Write $\mathsf{P}(\xi,q)$ for the sum of the terms of weight $m_{\mathbf a}$. At a general point $(x_0,q_0) \in S$, assign weight $a_i$ to the centered coordinates $x_i$ and $q_i$. Evaluating the coefficients at this point gives the initial form of $f$, namely $G = \mathsf{P}(x-q,q_0)$. Hence
\[
    \partial_x\partial_q\log G = -\Hess_\xi\log\mathsf{P}(x-q,q_0).
\]
Generic invertibility would imply by \eqref{eq:initial-form} that $m_{\mathbf a} = 2\sum_i a_i$. Equality in \eqref{eq:wt} would then hold on an open subset of $S$ projecting onto a nonempty open subset of $\overline X$, contrary to Theorem~\ref{rigid}.

Suppose that $G_k$ is not a power of a linear form. With all weights equal to one, the preceding argument gives $\det\Hess\log G_k = 0$. Lemma~\ref{lem:log-hessian} now shows that $G_k$ depends on exactly two independent linear forms. By constant rank the kernel of $\mathbf{h} \mapsto \partial_{\mathbf{h}} G_k$ defines a holomorphic line field along $S$. Straighten it on $X$ and transfer the coordinates to $\overline X$ via the graph. Denote the differences of two first integrals by $\xi' = (\xi'_1,\xi'_2)$ and the remaining difference by $\tau = s-u$. In these coordinates $G_k$ is a binary form in $\xi'$.

We first show that $f \in (\xi'_1,\xi'_2)^k$. Otherwise, keeping $\tau$ of weight $1$, increase the common weight $\delta_{\perp}$ of $\xi'_1,\xi'_2$ from $1$ until a term of $\xi'$-degree $< k$ first attains weight $k\delta_{\perp}$. Only the lowest power of $\tau$ in each degree matters, so $\delta_{\perp}$ exists and is rational. With $j_0$ the smallest positive exponent of $\tau$ in the new initial form, write
\[
    \mathsf{P}(\xi',\tau,q) = G_k(\xi',q) + \tau^{j_0} \mathsf{P}_i(\xi',q) + O(\tau^{j_0+1}),
\]
where $\mathsf{P}_i$ is homogeneous of degree $i < k$ in $\xi'$ and $j_0 = \delta_{\perp}(k-i) > 1$. As $\det\Hess\log \mathsf{P} = 0$, Lemma~\ref{lem:log-hessian} gives a nonzero constant direction annihilating $\mathsf{P}$ for fixed general $q$. At $\tau = 0$ its $\xi'$-component annihilates $G_k$, so this component vanishes. But then $\mathsf{P}$ would be independent of $\tau$, contrary to the choice of weights.

Now $f \in (\xi'_1,\xi'_2)^k$. For general $\tau,q$ put $\xi' = t\widehat{V}'$ with $\widehat{V}'$ a direction where the degree-$k$ term of $f$ in $\xi'$ is nonzero. Since $f$ has order $k$ in $\xi'$, multiplying each transverse row and column of $M$ by $t$ keeps all entries bounded. Thus $\det M = O(t^{-4})$ and \eqref{eq:basic} gives $k \leq 4$. Choose a general linear combination $\rho$ of $\xi'_1,\xi'_2$ such that
\[
    \ord_t \rho = \min\{\ord_t \xi'_1,\ord_t \xi'_2\}
\]
along a general inverse branch \eqref{eq:branch} and $G_k$ is nonzero on $\{\rho = 0\} \setminus \{0\}$ in the $\xi'$-plane. Complete $\rho$ to transverse linear coordinates $(\rho,w)$ by the same linear change in the two coordinate systems. By construction $Z = w/\rho$ is bounded, and we have \eqref{eq:substitution} with $\mu_0 = 0$, $e = 1$, and $l = k$. On $s = u$ the polynomial
\[
    P(Z,u,q) = G_k(1,Z,q)
\]
has degree $k$ with leading coefficient nonzero nearby. Our assumption on the binary form gives two or more distinct roots, one of multiplicity at least three by Lemma~\ref{double}. Thus $k = 4$, with a triple and a simple root on $s = u$.

The simple root of $P$ extends holomorphically by the implicit function theorem. Denote the triple root by $\alpha_0(s)$ on $s = u$, suppressing $q_1,q_3$. Subtracting the simple root from the sum of the roots shows that the triple root is holomorphic there. Removing the simple linear factor from $P$ leaves a cubic with holomorphic coefficients. At general parameters, every root $\alpha$ of this cubic is the limit of $W/\rho$ for some root $W = \rho\alpha+O(\rho^{1+\epsilon})$ of $f$ of multiplicity at most three. Indeed, the zeros of $\widetilde f$ converge with multiplicity to those of $P$. Applying \eqref{eq:root} with $z = \rho$ gives $\alpha_s\alpha_u = 0$, so locally $\alpha$ depends on at most one of $s$ and $u$. Continuing the cubic equation in the other variable to $s = u$ gives $\alpha = \alpha_0(s)$ or $\alpha = \alpha_0(u)$.

If both distinct values occur, write $\alpha_1$ for the double root and $\alpha_2$ for the simple root. Their difference $d_\alpha = \alpha_2-\alpha_1$ has a simple zero along $s = u$ at a general point because $\alpha_0$ is nonconstant. Near the triple root we have
\[
    P(\alpha_1+d_\alpha Y,s,q)
    = d_\alpha^3 E_0(\alpha_1+d_\alpha Y,s,q)Y^2(Y-1),
\]
where $E_0$ is a unit. Divide by $d_\alpha^3$ and differentiate in $Y$. The derivative has a simple zero near $2/3$. At the corresponding critical point of $P$, the critical value $C_*$ vanishes to order three along $s = u$, whereas $P_{ZZ}$ vanishes to order one. For general $s \neq u$ this critical point lifts by the implicit function theorem to a zero of $\widetilde f_Z$. Substituting $f_* = \rho^4(C_*+O(\rho))$ and $f_{ww}|_* = \rho^2\widetilde f_{ZZ}|_*$ into \eqref{eq:critical-limit} gives
\[
    \frac{U|_{\rho=w=0}}{P_{ZZ}} = -4\partial_s\partial_u\log C_*.
\]
This is impossible, since the pole along $s = u$ is simple on the left and double on the right.

Suppose finally that the triple root of $P$ persists for general parameters. In a small disk about this root in the $Z$-plane, $\widetilde f$ has three zeros and $\widetilde f_Z$ has two, counted with multiplicity, for small $\rho \neq 0$. If the three zeros of $\widetilde f$ give $r_*$ distinct points, only $3-r_*$ zeros of $\widetilde f_Z$ lie on $\{\widetilde f = 0\}$. Weierstrass preparation for $\widetilde f_Z$ at the triple root gives a monic quadratic in $Z$. As in Section~\ref{sec:multiple-roots}.3, the roots of its squarefree part admit Puiseux expansions in $\rho$ with holomorphic coefficients near general parameters. Thus $r_* \geq 2$ would give a critical branch off $\{f = 0\}$ with $\rho^{-2}f_{ww}|_* \to 0$ since $P_{ZZ}$ vanishes at the triple root. This contradicts \eqref{eq:critical-limit}. Hence $f$ is a unit times $(w-W_1)^3(w-W_2)$. The simple root $W_2/\rho$ of $\widetilde f$ extends across $s = u$ by the implicit function theorem. Near the triple root, the monic Weierstrass cubic of $\widetilde f$ in $Z$ is $(Z-W_1/\rho)^3$ for general parameters. Its quadratic coefficient divided by minus three extends $W_1/\rho$ holomorphically across $s = u$, preserving the factorization. Along the inverse branch, $Z$ tends to the triple root by Lemma~\ref{double}. Thus $w-W_1 = o(\rho)$, while $(w-W_2)/\rho$ tends to a nonzero limit. But $f_w/f \sim 3/(w-W_1)$ is incompatible with $\rho = O(t)$ and $tf_w/f = O(1)$.
\end{proof}

\subsection{Multiplicity along the graph}

\begin{proposition}\label{pure}
If $(X,g)$ is inhomogeneous, then $f$ has order three along $S$ and its initial form is the cube of a linear form in the normal variables.
\end{proposition}

\begin{proof}
Corollary~\ref{cor:range} and Proposition~\ref{prop:pure} give $3 \leq k < 6$ and $G_k = \ell_S^k$ for a linear form $\ell_S$. Assume for a contradiction that $k \geq 4$.

Choose coordinates with $X_i = q_i$ along $S$ and with $X_3-q_3$ occurring in $\ell_S$. Dividing $\ell_S$ by this coefficient gives $w$. Put
\[
    \begin{aligned}
        r_i & = X_i-q_i \enspace (i = 1,2), \\
        r_3 & = w = X_3-q_3-\sum_{i = 1}^2 A_i(q)r_i.
    \end{aligned}
\]
Give $r_i$ weight $a_i$. To apply \eqref{eq:wt} at $(x_0,q_0) \in S$, use the same linear change on $X$ and $\overline X$, with the constant coefficients $A_i(q_0)$. This changes $w$ by terms $(A_i(q)-A_i(q_0))r_i$ of weight at least $a_i + \min_j a_j$.

We count a monomial if its coefficient is nonzero as a germ in $q$. Only finitely many terms enter each minimum below, which is attained at general $q$. Keep $r_1,r_2$ of weight $1$ and increase the weight $\delta_1$ of $w$ from $1$ to $2$. If $w^k$ were the unique term of least weight for $1 \leq \delta_1 < 2$, then at $\delta_1 = 2$ the weighted order of $f$ would be at least $2k \geq 8$. Each correction $(A_i(q)-A_i(q_0))r_i$ has weight at least $2$, so this lower bound survives the replacement of $A_i(q)$ by $A_i(q_0)$. But \eqref{eq:wt} bounds the order by eight, and equality at general points would force homogeneity by Theorem~\ref{rigid}. Hence there is a first weight $\delta_1 \in (1,2)$ at which another monomial attains weight $k\delta_1$. Write $\mathsf{P}$ for the corresponding initial form. Only finitely many monomials have ordinary degree $\leq 2k$, so $\delta_1 \in \Q$. Since $2 > \delta_1$, replacing $A_i(q)$ by $A_i(q_0)$ preserves the initial form at a general point. As in Proposition~\ref{prop:pure}, generic invertibility of $\Hess\log \mathsf{P}$ would force equality in \eqref{eq:wt}. Hence $\det\Hess\log \mathsf{P} = 0$.

Fix a general $q$. By Lemma~\ref{lem:log-hessian}, some nonzero constant direction annihilates $\mathsf{P}$. It must annihilate $w$ as well, since the term of lowest ordinary degree is a multiple of $w^k$. Thus $\mathsf{P}$ involves only $w$ and one linear combination of $r_1,r_2$. The second monomial ensures that both variables occur.

Near a general point the map $\mathbf{h} \mapsto \partial_{\mathbf{h}} \mathsf{P}$ has constant rank $2$, so its kernel defines a holomorphic line field. Straighten this field on $X$ and transfer the coordinates to $\overline X$. Denote by $\widehat{x},\widehat{z}$ the differences of two first integrals and by $\widehat{y}$ the remaining difference. After a linear change of the first integrals, the original $w$ is a nonzero multiple of $\widehat{z}-A_*(q)\widehat{x}$ modulo terms of order $\geq 2$. We now write $w = \widehat{z}-A_*(q)\widehat{x}$. The other linear form is $\gamma_1(q)\widehat{x} + \gamma_2(q)w$ modulo terms of order $\geq 2$, where $\gamma_1(q) \neq 0$ by linear independence. For weights $(1,1,\delta_1)$ on $(\widehat{x},\widehat{y},w)$, the original coordinates $r_1,r_2$ have weight $\geq 1$, while the original $w$ has weight $\delta_1$ since $1 < \delta_1 < 2$. Consequently all terms of weight $> k\delta_1$ still have weight $> k\delta_1$. The two linear forms contribute nonzero multiples of $w$ and $\widehat{x}$, respectively, so the initial form in these coordinates still depends on both $w$ and $\widehat{x}$. Omitting the parameter $q$, write it as $\mathsf{P}_0(\widehat{x},w)$.

In the expansion of $f$, give $(\widehat{x},\widehat{y},w)$ weights $(\delta_2,1,\delta_1\delta_2)$ and let $\delta_2$ increase from $1$ to $1/(\delta_1-1)$. For terms independent of $\widehat{y}$ this merely multiplies all weights by $\delta_2$, leaving the initial form $\mathsf{P}_0$ unchanged. Suppose a term involving $\widehat{y}$ first appears in the initial form $\mathsf{P}$ at some $\delta_2 < 1/(\delta_1-1)$. Here too $\delta_2 \in \Q$, since only finitely many monomials can have weight $\leq k\delta_1\delta_2$ in this interval. All three partial derivatives of $\mathsf{P}$ are now nonzero. Their weighted degrees are distinct because $1 < \delta_2 < \delta_1\delta_2$, so they are linearly independent over $\C$. By Lemma~\ref{lem:log-hessian}, $\det\Hess\log \mathsf{P} \not\equiv 0$. Since $(A_*(q)-A_*(q_0))\widehat{x}$ has weight at least $\delta_2 + 1 > \delta_1\delta_2$, replacing $A_*(q)$ by $A_*(q_0)$ leaves the initial form unchanged. As in Proposition~\ref{prop:pure}, equality holds in \eqref{eq:wt}, contradicting Theorem~\ref{rigid}.

Thus at $\delta_2 = 1/(\delta_1-1)$, the weighted order of $f$ is at least $k\delta_1\delta_2$. At this endpoint $\delta_2 + 1 = \delta_1\delta_2$, so $(A_*(q)-A_*(q_0))\widehat{x}$ has weight at least $\delta_1\delta_2$. Replacing $A_*(q)$ by $A_*(q_0)$ therefore preserves the lower bound. Since
\[
    2(\delta_2 + 1 + \delta_1\delta_2) = 4\delta_1\delta_2 \leq k\delta_1\delta_2,
\]
Theorem~\ref{rigid} gives a contradiction again. Hence $k = 3$.
\end{proof}

\section{Local equations for a subvariety containing the graph}\label{sec:local-equations}

We look for a smooth local branch $T$ of a codimension-two subvariety with $S \subset T$ and coordinates on $X$ and $\overline X$ in which $T$ has equations $x_1 = q_1$ and $x_3 = q_3$.

\begin{lemma}\label{match}
Let $T \subset X \times \overline X$ be an irreducible algebraic subvariety of codimension two containing $S$. Suppose that at a general smooth point of $T$ the polynomial $\Delta_T(\theta)$ defined by \eqref{eq:Delta} vanishes identically in $\theta$. Near a general point of $S$, every local branch of $T$ containing $S$ is smooth. For each such branch there are coordinates $x = (x_1,s,x_3)$ on $X$ and $q = (q_1,u,q_3)$ on $\overline X$ in which $S$ is given by $x = q$ and the branch by $x_1 = q_1$, $x_3 = q_3$.
\end{lemma}

\begin{proof}
The dominance of both projections of $T$ follows by restriction to $S$. Near a general point of $T$, write $x = (s,\mathbf{r})$ and $\xi = \mathbf{r}-\Phi(s,q)$ as in Section~\ref{sec:infty}, with $s$ scalar. Pick a local generator $\mathcal{W}(s,q)$ of $\ker \Phi_q$ with one entry identically $1$. Taking $(1,\Phi_s)$ and $\mathcal{W}$ as bases of the two one-dimensional kernels in \eqref{eq:Delta}, we obtain $\Delta_T(\theta) = -\theta^t\Phi_{sq}\mathcal{W}$. Since this polynomial vanishes identically in $\theta$, we have $\Phi_{sq}\mathcal{W} = 0$. Differentiate $\Phi_q\mathcal{W} = 0$ in $s$ to get $\Phi_q\mathcal{W}_s = 0$. Then $\mathcal{W}_s$ is a multiple of $\mathcal{W}$, and the normalization gives $\mathcal{W}_s = 0$.

Consider the rational map
\[
    \begin{aligned}
        T & \dashrightarrow \PP(T\overline X), \\
        (x,q) & \longmapsto (q,[\ker \xi_q]),
    \end{aligned}
\]
sending a general point of $T$ to the tangent line of its fiber over $x$. The identity $\mathcal{W}_s = 0$ shows that this line depends locally only on $q$. Since $T$ dominates $\overline X$, the map has generic rank $3$. The Zariski closure of its image is therefore generically finite over $\overline X$. Over a nonempty Zariski open subset of $\overline X$ the projection is finite \'etale and its local sections give finitely many distinct holomorphic line fields. As $S$ dominates $\overline X$, these fields are defined near the image of a general point of $S$.

Fix an irreducible local branch of $T$ containing $S$. Lift a local generator of each line field on $\overline X$ by setting its first component equal to zero. For each lift the derivatives of the local defining equations cut out an analytic subset of the branch. On the smooth locus this is precisely the set of points of tangency. These subsets cover a dense open set, so by irreducibility one of the lifted fields is tangent to the branch. For local generators $f_i$ of its reduced ideal, the derivatives along this field vanish on the smooth locus and hence belong to the ideal. The $f_i$ satisfy a homogeneous linear system along the flow, which therefore preserves the branch. Write $S$ as $q = \sigma_S(x)$ and denote the flow on $\overline X$ by $\Psi_{t'}$. Since the field never vanishes,
\[
    (x,t') \longmapsto \big(x,\Psi_{t'}(\sigma_S(x))\big)
\]
embeds a four-dimensional germ into the branch. By irreducibility, this germ coincides with the branch, which is therefore smooth. Straightening the field on $\overline X$ to $\partial_u$ and transporting the coordinates to $X$ via $\sigma_S$ yields the desired equations.
\end{proof}

\subsection{A component of the singular locus containing \texorpdfstring{$S$}{S}}

We now construct a smooth local branch $T$ of a codimension-two component of $\Sing(D_{\mathrm{red}})$ containing $S$ along which $f$ has multiplicity three. Lemma~\ref{match} will give coordinates in which the branch and the graph have equations
\[
    \begin{gathered}
        x = (x_1,s,x_3) \text{ and } q = (q_1,u,q_3), \\
        z = x_1-q_1 \text{ and } w = x_3-q_3, \\
        T = \{z = w = 0\} \text{ and } S = T \cap \{s = u\}.
    \end{gathered}
\]

\smallskip
\noindent\emph{The reduced case.}
Suppose $D$ is reduced near a general point of $S$, so that $\Sing D$ has codimension at least two there. By Section~\ref{sec:res} the singular locus of a general normal slice at $S$ has dimension at most one, and Lemma~\ref{lem:residues} excludes an isolated singularity since $\Delta_S = 1$. Consider any codimension-two component of $\Sing D$ containing $S$. It dominates both factors and coincides locally with $\Sing D$ at a general point. Applying the same description of the singular locus there gives an isolated singularity in a general transverse slice. Thus $\Delta_T = 0$ by Corollary~\ref{cor:trace}. By Lemma~\ref{match} the local branches through a general point of $S$ are smooth and the fibers of both projections have only finitely many tangent directions there.

In coordinates with $S = \{x = q\}$, take a general linear form $\ell_T$ as in Lemma~\ref{lem:residues}, nonzero on each of these directions. Set $s = \ell_T(x)$ and $u = \ell_T(q)$. Complete $\tau = s-u$ to linear coordinates $(\tau,\mathbf{w})$ in the normal variables with $\mathbf{w} = (w_1,w_2)$. The second assertion of Lemma~\ref{lem:residues} gives a branch of singular points of the plane sections at fixed $(\tau,q)$ for which
\[
    F(\tau,\mathbf{w},q) \notin J(F)
\]
at a general point. By the proof of Lemma~\ref{lem:residues} the critical locus of $F$ is finite over $(\tau,q)$, so all critical points in each plane are isolated. The choice of $\ell_T$ in Lemma~\ref{lem:residues} gives $F_\xi = 0$ at every singular point of a nearby section. By Section~\ref{sec:res} the branch lies in $\Sing D$. Its parametrization on the finite cover of the $\tau$-disk extends across $\tau = 0$. This finite map has irreducible domain, so its image is irreducible and analytic. It dominates $(\tau,q)$ and contains an open subset of $S$ over $\tau = 0$, hence is a four-dimensional local branch $T$ of one of the components just considered. Since $\ell_T$ is nonzero on each fiber direction, we can complete the two first integrals on each factor in Lemma~\ref{match} by $s$ and $u$, respectively. At fixed $(s,q)$ the new coordinates $(z,w)$ parametrize the same plane section. We keep the local frames fixed in this change of coordinates. Thus $F \notin J(F)$ in $(z,w)$ by the chain rule.

If the singularity had multiplicity two, Weierstrass preparation and completion of the square would give ${w'}^2 + z^{m_2}$ up to a unit and a change of coordinates. For $F = \mathcal U_2({w'}^2 + z^{m_2})$ with $\mathcal U_2$ a unit, the Euler vector field $\mathcal V_2 = \tfrac12 w'\partial_{w'}+\tfrac{1}{m_2}z\partial_z$ satisfies $\mathcal V_2 F = (1+\mathcal V_2\mathcal U_2/\mathcal U_2)F$. The coefficient of $F$ is a unit since $\mathcal V_2$ vanishes at the origin, giving $F \in J(F)$, a contradiction. Thus $f \in (z,w)^3$ at general points of $T$. The coefficients of degree less than three then vanish along $T$ near $S$ by holomorphicity. Proposition~\ref{pure} rules out higher order, so $\ord_T f = 3$.

\smallskip
\noindent\emph{The nonreduced case.}
Suppose instead that $D$ is nonreduced near a general point of $S$. By Proposition~\ref{pure} the order of $f$ is $3$ on an open subset of $S$. The orders of the local factors are upper semicontinuous and their sum, counted with multiplicity, is constant. Each order is therefore locally constant along $S$. Every factor through the point vanishes on the graph and any repeated factor has order one. If $f = U_1\ell^3$ with $U_1$ a unit, then $\ell$ vanishes on the graph and $d \ell \neq 0$. Differentiation along the graph gives $d_q \ell \neq 0$ on $S$. All limits of $t\partial_q\log f$ over a fixed point of $S$ would lie on the single line spanned by $d_q \ell$, whereas \eqref{eq:branch} allows an open set of directions. We are left with
\[
    f = U_1\ell_1^2\ell_2,
\]
where $\ell_1,\ell_2$ are distinct smooth factors vanishing along $S$. By Proposition~\ref{pure} they have the same tangent hyperplane there. Take an irreducible local branch $T$ of $\{\ell_1 = \ell_2 = 0\}$ containing $S$. This is a branch of a codimension-two algebraic component $T_0$ of $\Sing(D_{\mathrm{red}})$, dominant under both projections.

At a general point of $T$ both projections are submersions, so Lemma~\ref{lem:cubic-factors} applied to $U_1\ell_1^2\ell_2$ gives $\Delta_T \equiv 0$. On the smooth locus where the projections are submersions this condition is algebraic. It therefore holds at a general point of $T_0$, and Lemma~\ref{match} gives the required coordinates near a general point of $S$. Since $\ell_1$ and $\ell_2$ vanish along $T$, we again have $\ord_T f = 3$.

We have proved $f \in (z,w)^3$ in both cases. By Proposition~\ref{pure} the cubic term along $S$ is the cube of a linear form in $(z,w)$. Applying the same linear change to $(x_1,x_3)$ and $(q_1,q_3)$, we can make the coefficient of $w^3$ nonzero. Weierstrass preparation now gives
\[
    f = \mathcal{U}\big(w^3 + \widehat{c}_2(z,s,q)w^2 + \widehat{c}_1(z,s,q)w + \widehat{c}_0(z,s,q)\big),
\]
where $\mathcal{U}$ is a unit. To see that $\ord_z \widehat{c}_i \geq 3-i$, use the fact that the monic cubic belongs to $(z,w)^3$, differentiate $i$ times in $w$ and set $w = 0$. For general $(z,s,q)$ the cubic has at least two distinct roots. Otherwise it would equal $(w + \widehat{c}_2/3)^3$ identically by holomorphicity. Then $D_{\mathrm{red}}$ would be smooth near $S$, contrary to $T \subset \Sing(D_{\mathrm{red}})$.

\section{Orders of the differences of the roots of the cubic}\label{sec:split}

Write $\mu_0 = -\widehat{c}_2/3$ for the mean of the roots of the Weierstrass polynomial in Section~\ref{sec:local-equations}, counted with multiplicity. In the coordinate $\widetilde{w} = w-\mu_0$ the quadratic term drops out and we have
\[
    f = \mathcal{U}(\widetilde{w}^3 + \widetilde{A}\widetilde{w} + \widetilde{B}),
\]
where $\mathcal{U}$ is a unit and $\widetilde{A},\widetilde{B}$ are holomorphic in $(z,s,q)$. The bounds on the coefficients $\widehat{c}_i$ translate into
\[
    \mu_0 = O(z), \widetilde{A} = O(z^2), \text{ and } \widetilde{B} = O(z^3).
\]
At a general point of $T$, define
\[
    p_T = \min\left\{\frac{\ord_z \widetilde{A}}{2},\frac{\ord_z \widetilde{B}}{3}\right\},
\]
with $\ord_z 0 = +\infty$. The cubic has at least two distinct roots for general parameters, so $1 \leq p_T < \infty$. Suppress $(s,q)$ and write $\widehat{G}(z,\widetilde{w})$ for the $(1,p_T)$-initial form of $\widetilde{w}^3 + \widetilde{A}\widetilde{w} + \widetilde{B}$. If $\widehat{G}(1,\widetilde{w})$ had a triple root, the missing $\widetilde{w}^2$ term would force this root to be zero, contrary to the presence of a nonzero lower term.

\begin{lemma}\label{split}
At a general point of $T$ the roots $\widehat{w}_1,\widehat{w}_2,\widehat{w}_3$ of the Weierstrass polynomial satisfy
\[
    \min_{1 \leq i < j \leq 3}\ord_z(\widehat{w}_i-\widehat{w}_j) = p_T = 2.
\]
Moreover, for $\rho = z$, $e = p_T$ and $l = 3p_T$ in \eqref{eq:substitution}, the polynomial $P$ has a triple root along $s = u$ and is of the form
\[
    P(Z,s,q) = \mathcal U_0(Z-\alpha)^2(Z+2\alpha),
\]
where $\mathcal U_0 = \mathcal U|_{z=w=0}$ and $\alpha$ is holomorphic and vanishes to order exactly two along $s = u$ near a general point.
\end{lemma}

\begin{proof}
Pass to a finite cover and set $\widetilde{w} = z^{p_T} Z$. The three roots in $Z$ tend to the roots of $\widehat{G}(1,Z)$ with multiplicity. At least two limits are distinct, so the minimum order of $\widehat{w}_i-\widehat{w}_j$ is $p_T$. Now pick a critical point $\widehat{Z}_0$ of $\widehat{G}(1,Z)$ with $\widehat{G}(1,\widehat{Z}_0) \neq 0$. Such a point exists since the $n_* \geq 2$ distinct roots account for only $3-n_*$ of the two zeros of the derivative, counted with multiplicity. Set
\[
    \widehat{F}(z,Z,s,q) = z^{-3p_T}f(z,\mu_0 + z^{p_T} Z,s,q).
\]
By the choice of weights, $\widehat{F}$ has no negative powers of the covering variable. It is holomorphic and at $z = 0$ reduces to a nonzero multiple of $\widehat{G}(1,Z)$. The chain rule gives
\[
    \widehat{F}_Z = z^{-2p_T}f_w \text{ and } \widehat{F}_{ZZ} = z^{-p_T}f_{ww}.
\]
Near $\widehat{Z}_0$, Weierstrass preparation for $\widehat{F}_Z$ gives a polynomial of degree one or two. In the quadratic case the discriminant either vanishes identically or, near general parameters, factors as a power of the covering variable times a unit. After at most one further double cover we can take its square root. In either case we obtain a branch of $\widehat{F}_Z = 0$ tending to $\widehat{Z}_0$ and depending holomorphically on the parameters. On the corresponding branch $w = W(z,s,q)$ of $f_w = 0$ we have $W = O(z)$. The scaling formulas give $f_* = z^{3p_T}(C_* + o(1))$ with $C_* \neq 0$ and $f_{ww}|_* = O(z^{p_T})$. Hence \eqref{eq:critical-limit} gives $p_T \leq 2$.

Since $3p_T \leq 2p_T+2$, we can apply Lemma~\ref{double} once we show that $Z = (w-\mu_0)/z^{p_T}$ is bounded along a general inverse branch \eqref{eq:branch}. The bounds $\ord_z\widetilde{A} \geq 2p_T$ and $\ord_z\widetilde{B} \geq 3p_T$ extend across $s = u$ by holomorphicity. Thus the monic cubic in $Z$ has locally bounded coefficients and all its roots are bounded. By Lemma~\ref{centre}, $(z,w,s-u) = O(t)$ and $tf_w/f = O(1)$. Also $z \not\equiv 0$, since $D_\eta x$ is invertible for $t \neq 0$. If $\ord_t(w-\mu_0) < p_T\ord_t z$, the root bound would give $w-\widehat w_i \sim w-\mu_0$ for all $i$. In that case
\[
    \begin{aligned}
        f & \sim \mathcal{U}_0(w-\mu_0)^3, \\
        \frac{f_w}{f} & = \frac{\mathcal{U}_w}{\mathcal{U}} + \sum_{i=1}^3\frac{1}{w-\widehat w_i} \sim \frac{3}{w-\mu_0}.
    \end{aligned}
\]
As $w-\mu_0 = O(t)$, the bound on the logarithmic derivative forces $\ord_t(w-\mu_0) = 1$, giving $\kappa = 3$ in contradiction to $\kappa \geq 6$ in \eqref{eq:ord}. Hence $Z$ is bounded. Lemma~\ref{double} gives a triple root of $P(Z,s,q) = \widehat F(0,Z,s,q)$ along $s = u$.

Suppose for a contradiction that $P$ has three distinct roots for general parameters. By Weierstrass preparation, $f_w = \mathcal V_0(w-W_+)(w-W_-)$ with $\mathcal V_0$ a unit. In the $Z$-coordinate the critical points tend to the roots of $P_Z$ with multiplicity by the locally uniform convergence $\widehat F_Z \to P_Z$. Neither limiting critical value vanishes, since the cubic has only simple roots. Thus $f|_\pm = z^{3p_T}(C_\pm+o(1))$ with $C_\pm \neq 0$. Even if the two critical points have the same limit, \eqref{eq:critical-determinant} implies $W_+ \neq W_-$ for general $z \neq 0$. Substituting $f_{ww}|_\pm = \pm\mathcal V_0|_\pm(W_+-W_-)$, we obtain
\[
    \frac{z^2U|_+}{f_{ww}|_+}+\frac{z^2U|_-}{f_{ww}|_-}
    = \frac{z^2}{W_+-W_-}
    \left(\left.\frac{U}{\mathcal V_0}\right|_+ -
    \left.\frac{U}{\mathcal V_0}\right|_-\right) = O(z^2).
\]
The divided difference is bounded because the quotient of the two units is holomorphic. Applying \eqref{eq:critical-limit} to the two summands gives $\partial_s\partial_u\log(C_+C_-) = 0$. The product of the critical values of $P$ is symmetric in the roots of $P_Z$ and extends holomorphically across $s = u$, where it vanishes since $P$ has a triple root. Thus $C_+C_-$ is a positive power of $s-u$ times a unit near a general diagonal point, and $\partial_s\partial_u\log(C_+C_-)$ has a double pole, a contradiction.

Since $P$ has no quadratic term and has at least two distinct roots at general parameters, it follows that $P = \mathcal U_0(Z-\alpha)^2(Z+2\alpha)$. The double root $\alpha$ is meromorphic by the coefficients of $P$ and hence holomorphic by integrality. It vanishes along $s = u$. At the simple critical point $-\alpha$ we have $P(-\alpha) = 4\mathcal U_0\alpha^3$ and $P_{ZZ}(-\alpha) = -6\mathcal U_0\alpha$. For general parameters off the diagonal, the implicit function theorem lifts this critical point to a zero of $\widehat F_Z$, and \eqref{eq:critical-limit} gives
\[
    \lim_{z \to 0} z^{2-p_T}\frac{U|_*}{\widehat F_{ZZ}|_*}
    = -3p_T\partial_s\partial_u\log(4\mathcal U_0\alpha^3).
\]
The right-hand side has a double pole along $s = u$. If $p_T < 2$, the left-hand side would vanish for general parameters. Hence $p_T = 2$, and the limit on the left is $-U|_{z=w=0}/(6\mathcal U_0\alpha)$. Comparing pole orders shows that $\alpha$ vanishes to order exactly two.
\end{proof}

\begin{proof}[Proof of Theorem~\ref{main}]
Write $\mu_0 = cz+\nu_2 z^2+O(z^3)$ with $c,\nu_2$ holomorphic in $(s,q)$. By Lemma~\ref{split}, at a general point of $T$ all three roots have tangent line $w = cz$, but $(w-cz)/z^2$ has two distinct limits, namely $\alpha_1 = \nu_2+\alpha$ and $\alpha_2 = \nu_2-2\alpha$. For each $i = 1,2$ choose a root with Puiseux expansion $W = cz+\alpha_i z^2+O(z^{2+\epsilon})$ for some $0 < \epsilon \leq 1$. Put $\delta = c_{q_1}+cc_{q_3}$. Substitution into the two functions in \eqref{eq:root} gives
\[
    \begin{aligned}
        \beta_1 & = c+z(2\alpha_i-\delta)+O(z^{1+\epsilon}), \\
        \beta_2 & = -zc_u+z^2(c_uc_{q_3}-(\alpha_i)_u)+O(z^{2+\epsilon}).
    \end{aligned}
\]
The constant term yields $c_sc_u = 0$, so at least one of $c_s$ and $c_u$ vanishes identically. In either case the coefficient of $z$ in \eqref{eq:root} gives
\[
    c_s(\alpha_i)_u+c_u(\alpha_i)_s = 0.
\]
Subtracting the two identities and dividing by three gives $c_s\alpha_u+c_u\alpha_s = 0$. Since $\alpha$ vanishes to order two along $s = u$, neither $\alpha_s$ nor $\alpha_u$ can vanish identically. Consequently $c_s = c_u = 0$.

Now $\delta$ is independent of $s,u$. The coefficient of $z^2$ in \eqref{eq:root} gives
\[
    (2\alpha_i-\delta)(\alpha_i)_{su} = 4(\alpha_i)_s(\alpha_i)_u.
\]
Putting $h_i = 2\alpha_i-\delta$, we obtain $h_i(h_i)_{su} = 2(h_i)_s(h_i)_u$, so $\partial_s\partial_u(1/h_i) = 0$ whenever $h_i \not\equiv 0$. But $h_1-h_2 = 6\alpha$ vanishes to order exactly two along $s = u$. If both $h_i$ vanish along the diagonal, choose one that is not identically zero. Its reciprocal has a pole of some order $m_* > 0$ there, so its mixed derivative has a pole of order $m_*+2$, a contradiction. Otherwise,
\[
    \frac{1}{h_1}-\frac{1}{h_2} = -\frac{6\alpha}{h_1h_2}
\]
vanishes to exact order two at a general point of the diagonal, so its mixed derivative is nonzero there, again a contradiction. Thus $(X,g)$ is homogeneous, and the identity component of its holomorphic isometry group acts transitively by Section~\ref{sec:global}.
\end{proof}

\section*{Use of artificial intelligence}

The author used ChatGPT (OpenAI) to help construct the examples, develop the proofs, check the intersection calculations, search the literature, and draft and revise the manuscript.

\end{document}